\documentclass[12pt, oneside, reqno]{amsart}
\usepackage{amssymb}
\usepackage{amsthm}
\usepackage{mathtools}
\usepackage[normalem]{ulem}
\usepackage{amsmath, geometry}
\usepackage{listings}
\usepackage{booktabs}
\usepackage[utf8]{inputenc}
\usepackage[english]{babel}
\usepackage[dvipsnames]{xcolor}
\usepackage{amsfonts}
\usepackage{lipsum}
\usepackage{subcaption}
\usepackage[backend=biber, style=numeric, doi=false, isbn=false, url=false, eprint=true]{biblatex}
\usepackage{csquotes}
\usepackage{tikz}
\usetikzlibrary{cd}
\usepackage{mathrsfs}
\usetikzlibrary{arrows}
\usepackage[makeroom]{cancel}
\usepackage{enumitem}
\usepackage{float}
\usepackage{graphicx} 
\usepackage{hyperref}

\definecolor{qqffff}{rgb}{0,1,1}
\definecolor{ttffcc}{rgb}{0.2,1,0.8}
\definecolor{ududff}{rgb}{0.30196078431372547,0.30196078431372547,1}
\definecolor{qqqqff}{rgb}{0,0,1}
\definecolor{ffffff}{rgb}{1,1,1}
\definecolor{ffqqqq}{rgb}{1,0,0}
\definecolor{qqffqq}{rgb}{0,1,0}
\definecolor{cqcqcq}{rgb}{0.7529411764705882,0.7529411764705882,0.7529411764705882}
\definecolor{xfqqff}{rgb}{0.4980392156862745,0,1}
\definecolor{ccwwff}{rgb}{0.8,0.4,1}
\definecolor{zzttqq}{rgb}{0.6,0.2,0}
\definecolor{cczzff}{rgb}{0.8,0.4,1}
\newcommand{\cat}{\mathbin{\Vert}}

\theoremstyle{definition}

\theoremstyle{plain}
\newtheorem{theorem}{Theorem}[section]
\newtheorem{lemma}[theorem]{Lemma}
\newtheorem{corollary}[theorem]{Corollary}
\newtheorem{proposition}[theorem]{Proposition}
\newtheorem{conj}[theorem]{Conjecture}

\theoremstyle{definition}
\newtheorem{example}[theorem]{Example}

\newtheorem{remark}[theorem]{Remark}

\newcommand{\lex}{<_{\mathrm{lex}}}
\newcommand{\del}{\mbox{del}}
\newcommand{\lk}{\mbox{lk}}
\DeclareMathOperator{\ind}{Ind}

\newcommand{\ZZ}{\mathbb{Z}}
\newcommand{\calS}{\mathcal{S}}
\newcommand{\calF}{\mathcal{F}}

\newcommand\gen[1]{\left\langle #1 \right\rangle}

\numberwithin{equation}{section}
\newcommand\Set[2]{\left\lbrace #1 \;\middle\vert\; #2 \right\rbrace}
\newcommand\set[1]{\left\lbrace #1 \right\rbrace}

\DeclareMathOperator{\tr}{tr}

\allowdisplaybreaks

\title[Shellable but not vertex decomposable circulants ]{An infinite family of shellable independence complexes that are not vertex decomposable}

\author{Jounglag Lim}
\address{School of Mathematical and Statistical Sciences, Clemson University, Clemson, South Carolina 29634 U.S.A.}
\email{\href{mailto:joungll@clemson.edu}{joungll@clemson.edu}}

\author{Henry Potts-Rubin}
\address{Department of Mathematics, Bowdoin College, Brunswick, Maine 04011 U.S.A.}
\email{\href{mailto:h.pottsrubin@bowdoin.edu}{h.pottsrubin@bowdoin.edu}}

\author{Adam Van Tuyl}
\address{Department of Mathematics and Statistics, McMaster University, Hamilton, Ontario L8S 4L8 Canada}
\email{\href{vantuyla@mcmaster.ca}{vantuyla@mcmaster.ca}}
\date{}

\begin{document}
\begin{abstract}
Let $G_s$ denote the circulant graph $C_{4s}(1,s,2s)$ for
$s \geq 1$.
In 2017, Vander Meulen and Van Tuyl conjectured that the independence complex of $G_s$ is shellable but not vertex decomposable
for all $s \geq 4$.
In this paper, we verify this conjecture by 
showing that $\ind(G_s)$ is shellable for all $s \geq 1$, but not vertex decomposable for $s \geq 4$.  As an application, we show
that the difference between the number of connected
graphs on $n$ vertices 
whose independence complexes are shellable and the
number whose independence complexes are vertex decomposable
is a superpolynomial function.
\end{abstract}

\maketitle

\section{Introduction}

Let $G$ be a finite simple graph.
The \emph{independence complex} of $G$, denoted $\ind(G)$, is the simplicial complex whose faces are the independent sets of $G$.
For $s \geq 1$, define the graph
$$
G_s = C_{4s}(1,s,2s)
$$
where $C_{n}(a_1,\dots,a_k)$ is a \emph{circulant graph} on $\ZZ_{n}$, in which two vertices $u$ and $v$ are adjacent if and only if there is some index $i$ such that $u-v \equiv \pm a_i \pmod n$.
In 2017, Vander Meulen and Van Tuyl \cite{MR3739053} made
the following conjecture.

\begin{conj}\label{conjecture}
For every integer $s \geq 4$, the simplicial complex $\ind(G_s)$ is shellable but not vertex decomposable.
\end{conj} 

Conjecture~\ref{conjecture} concerns the gap between two well-studied
combinatorial properties. Every vertex decomposable simplicial complex is
shellable, but not conversely. Understanding when a shellable complex
fails to be vertex decomposable is an ongoing theme in discrete mathematics (see
\cite{MR1829741,HachimoriZiegler2000,MR1283293,VT2026}). Separating examples
are particularly scarce among independence complexes. Earl, Vander Meulen and Van Tuyl \cite{MR3499708} showed that the
independence complex of the graph $C_{16}(1,4,8)$, which is our $G_4$,
is shellable but not vertex decomposable. Vander Meulen and Van Tuyl
\cite{MR3739053} later observed that this graph belongs to the family $G_s$,
leading to Conjecture~\ref{conjecture}; in the same paper they constructed an
infinite family of graphs whose independence complexes are shellable but not
vertex decomposable, using lexicographical products and structural
results for well-covered graph products (see Topp and Volkmann
\cite{ToppVolkmann1992} and Brown and Hoshino \cite{MR2739910}). The graphs
$G_s$, by contrast, form a natural family of circulant graphs that 
are not built from a
product construction, and they contribute to the ongoing classification of
well-covered and Cohen--Macaulay circulant graphs \cite{MR3499708,MR3169680}.

In this paper, we prove Conjecture~\ref{conjecture}.
In Section~\ref{sec:background}, we introduce basic definitions and notation used throughout the paper.
In Section~\ref{sec: not VD}, we prove that $\ind(G_s)$ is not vertex decomposable by showing that for all $s \geq 4$ with $s \neq 5$, the last entry of the $h$-vector of $\del_{\ind(G_s)}(0)$ is negative.
The case $s=5$ is covered computationally via {\it Macaulay2} in \cite{MR3739053}.
In Section~\ref{sec. shellable}, we show that $\ind(G_s)$ is shellable for all $s \geq 1$, but with some details delayed
until Appendix \ref{AppendixA}. In Section \ref{sec:partition}, we leverage our result that
${\rm Ind}(G_s)$ is shellable but not
vertex decomposable to show that 
the number of shellable independence complexes
of connected graphs on $n$ vertices
that are not vertex decomposable is a superpolynomial function; this result
depends upon showing that the number of 
partitions of $4\lfloor \frac{n}{8} \rfloor$
forms a lower bound for this number (see
Theorem \ref{thm:compare_sh_vd}).

As a final comment, the year 2026 will undoubtedly be a turning point in mathematics due to the introduction of AI tools.  
The usage of AI tools in this project helped uncover a new shelling order of a simplicial complex, and hopefully the reader will find this feature a positive use of AI.   
As a pre-emptive warning, this shelling order is non-intuitive, and we have worked on finding  a balance between explaining all the details and conciseness. To complement the details provided in this paper,  we have built an online tool that you can access at \url{https://lagiautomata.github.io/shelling_of_G_s/} that explicitly shows the shelling order of ${\rm Ind}(G_s)$ for $s=3,...,9$.

\section{Background and notation}\label{sec:background}

For a positive integer $n$, we denote $[n] = \set{1,2,\dots,n}$ and $[n]_0 = \set{0,1,2,\dots,n}$.
Given a finite set $S$, a \emph{simplicial complex} $\Delta$ (on $S$) is a collection of subsets of $S$ that is closed under the subset relation and has $\set{v} \in \Delta$ for all $v \in S$.
The vertices of $\Delta$ are the elements of $S$, denoted $V(\Delta) = S$.  
Elements in $\Delta$ are called \emph{faces}, and maximal elements (under the subset relation) in $\Delta$ are called \emph{facets}. We write $\mathcal{F}(\Delta)$ to denote the set of all facets of $\Delta$.
If $F_1,\dots,F_m$ are the facets of $\Delta$, then we often write $\Delta = \gen{F_1,\dots,F_m}$.
The \emph{dimension} of a face $F \in \Delta$ is $\dim F = |F| - 1$.
We say $\Delta$ is \emph{pure} if every element in $\mathcal{F}(\Delta)$ has the same dimension, and we say $\Delta$ has \emph{dimension} $d-1$ if the maximum dimension of a face in $\Delta$ is $d-1$.

The \emph{union} and \emph{intersection} of two simplicial complexes are simply the set union and the set intersection, treating the simplicial complexes as sets.
A pure simplicial complex $\Delta$ is \emph{shellable} if there is a total order $F_1,\dots,F_m$ on its facets such that for all $2 \leq i \leq m$ and $1 \le j < i$, there is an index $j' < i$ such that $F_j \cap F_i \subseteq F_{j'} \cap F_i$ and $|F_{j'} \cap F_i| = |F_i| - 1$.

 A pure $(d-1)$-dimensional simplicial complex $\Delta$ is
\emph{vertex decomposable} if either $\Delta$ is a simplex
(that is, it has a single facet), or there exists a vertex $v$ (called a \textit{shedding vertex}) such that the deletion
$$
\del_\Delta(v)=\Set{F\in\Delta}{v\notin F}
$$
is pure of dimension $d-1$ and vertex decomposable, and the link
$$
\lk_\Delta(v)=\Set{F\in\Delta}{v\notin F,\,
F\cup\set{v}\in\Delta}
$$
is vertex decomposable.

\begin{figure}[htbp]
    \centering
    \begin{subfigure}{0.29\textwidth}
        \centering
        \includegraphics[width=\linewidth]{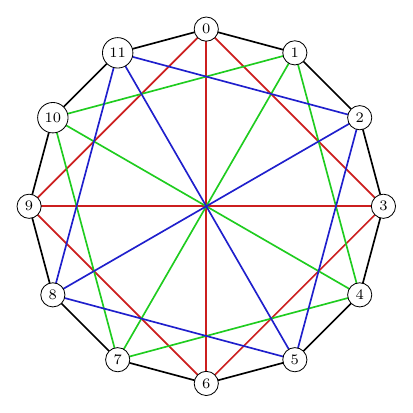}
    \end{subfigure}
    \qquad
    \begin{subfigure}{0.29\textwidth}
        \centering
        \includegraphics[width=\linewidth]{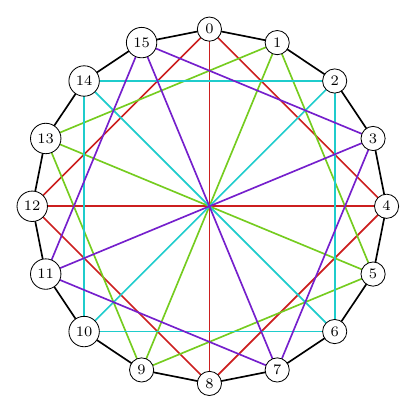}
    \end{subfigure}
    \qquad
        \begin{subfigure}{0.29\textwidth}
        \centering
        \includegraphics[width=\linewidth]{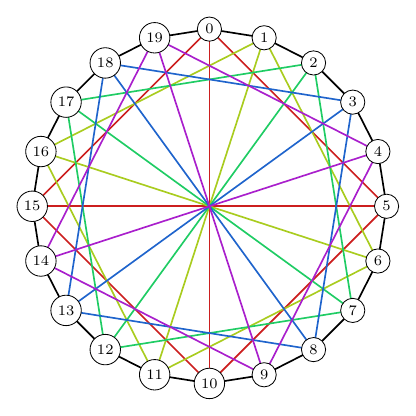}
    \end{subfigure}
    \caption{The graphs $G_3$, $G_4$, and $G_5$}
    \label{fig: Gs_circle}
\end{figure}

For a positive integer $s \geq 1$, the graph $G_s = C_{4s}(1,s,2s)$ is the finite simple graph on the set of vertices
$$
V(G_s) = \ZZ_{4s} = \set{0,1,\dots,4s-1}
$$
with distinct vertices $i$ and $j$ adjacent if and only if $i-j \equiv \pm a \pmod{4s}$ for some $a \in \set{1,s,2s}$.
When $s = 1$, we have $G_1 = C_4(1,2)$.
Consider the graphs $G_3$, $G_4$, and $G_5$ shown in Figure~\ref{fig: Gs_circle}.
The black edges forming a cycle come from the distance 1 condition of $G_s$, and the edges induced by the vertices of the same modulo $s$ classes come from distances $s$ and $2s$ in the definition of $G_s$.

\begin{figure}[htbp]
    \centering
    \begin{subfigure}{0.28\textwidth}
        \centering
        \includegraphics[width=\linewidth]{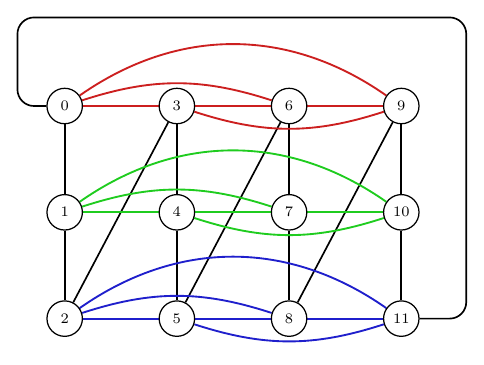}
    \end{subfigure}
    \qquad
    \begin{subfigure}{0.28\textwidth}
        \centering
        \includegraphics[width=\linewidth]{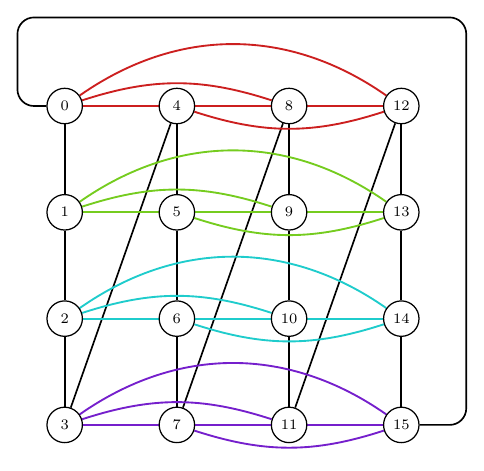}
    \end{subfigure}
    \qquad
        \begin{subfigure}{0.28\textwidth}
        \centering
        \includegraphics[width=\linewidth]{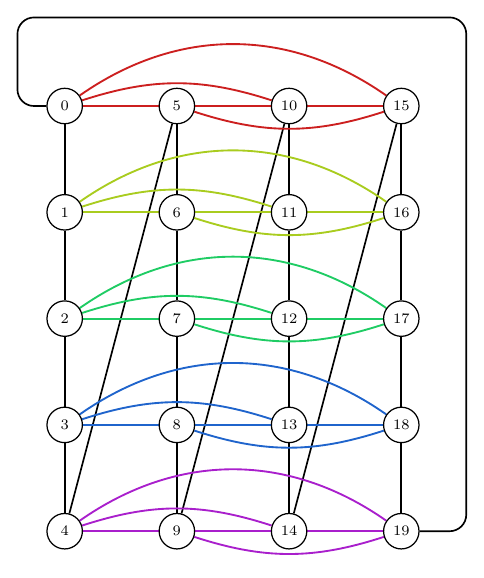}
    \end{subfigure}
    \caption{The graphs $G_3$, $G_4$, and $G_5$ in grid-fashion}
    \label{fig: Gs_grid}
\end{figure}

For $k \in [s-1]_0$, denote $R_k = \set{k,k+s,k+2s,k+3s}$.
In Figure~\ref{fig: Gs_circle}, the edges induced by the vertices in $R_k$ share the same color; for example, in $G_3$, the edges induced by $R_0 = \set{0,3,6,9}$ are red, the edges induced by $R_1 = \set{1,4,7,10}$ are green, and the edges induced by $R_2 = \set{2,5,8,11}$ are blue.
From this observation, the graphs $G_3$, $G_4$, and $G_5$ can be visualized in a grid-fashion as in Figure~\ref{fig: Gs_grid}.

\begin{figure}[htbp]
\centering
\includegraphics[width=0.7\textwidth]{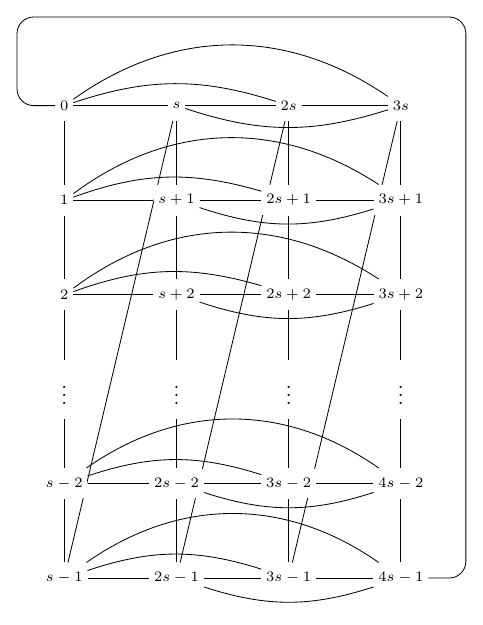}
\caption{General $G_s$ in grid-fashion}
\label{fig. Gs in grid}
\end{figure}

We refer to $R_k$ as the \emph{$k$-th row of $G_s$}.
In general, $G_s$ can be visualized as in Figure~\ref{fig. Gs in grid}.

This grid-like representation of $G_s$ is handy throughout the paper.
It is useful to observe that the induced graph on each $R_k$
is a $K_4$, a clique of size four. So $G_s$ consists of $s$ copies of $K_4$, where
each copy of $K_4$ is connected to the next $K_4$ in the exact same
way, except the last $K_4$ is attached to the first $K_4$ via a 
``twist''.
From Figure~\ref{fig. Gs in grid}, the following characterization of the facets of $\ind(G_s)$ is almost immediate.

\begin{lemma}\label{lem. char of facets}
	A set $F \subset \ZZ_{4s}$ is a facet of $\ind(G_s)$ if and only if we can write $F \in \ind(G_s)$ as a vector of the form
	$$
		F = F(a_0,\dots,a_{s-1}) = \Set{i + a_i\cdot s}{0 \leq i \leq s-1}
	$$
	where $a_i \in \ZZ_4$ satisfies
    \begin{center}
        \begin{enumerate}
            \item[(i)](Properness) $a_i \neq a_{i+1}$ for all $0 \leq i < s-1$, and
            \item[(ii)](Closing Condition) $a_{s-1} + 1 \neq a_0$ in $\ZZ_4$.
    \end{enumerate}
    \end{center}
\end{lemma}

In other words, looking back at Figure~\ref{fig. Gs in grid}, we can construct a facet of $\ind(G_s)$ by picking exactly one element in each row, i.e., a vertex in each $K_4$, avoiding picking vertices 
that would induce an edge between the various $K_4$'s.
Using Lemma \ref{lem. char of facets}, we will denote the vertices of $\ind(G_s)$ in two different notations.

\noindent\textbf{Notation}. For a vertex $i + sa$ in $\ind(G_s)$, we use the pair $(i,a)$ to denote the vertex (where $i \in [s-1]_0$ and $a \in [3]_0$).
We call $a$ in the pair $(i,a)$ the \emph{color}.  In terms
of Figure \ref{fig. Gs in grid}, the pair $(i,a)$ refers to picking
the $a$-th vertex in row $R_i$.
Also, we use the \emph{word} 
$$
f = f_0f_1\cdots f_{s-1}
$$
to denote the set $\Set{(i,f_i)}{i \in [s-1]_0, f_i \in \ZZ_4}$.
We refer to $f$ as a \emph{full word} when $f$ corresponds to a maximum independent set.
For example, for $s = 4$, the maximum independent set 
$\set{0,5,2,11}$ of $G_4$ can be written as
$$
\set{0,5,2,11} = \set{0, 1 + 1\cdot 4, 2 + 0\cdot 4, 3 + 2 \cdot 4} = \set{(0,0), (1,1), (2,0),(3,2)} = 0102.
$$

\begin{remark}\label{rmk: facets of Gs}
    Every \emph{partial word} (a color assignment to a subset of the indexed rows) which corresponds to an independent set in $\ind(G_s)$ can be extended to a full word of length $s$: at each unfilled row, at most two colors are forbidden by the already filled neighboring rows among the four choices.
    Consequently, every facet has $s$ vertices, and so $\ind(G_s)$ is pure.
\end{remark}

\section{\texorpdfstring{$\ind(G_s)$}{Ind(Gs)} \
is not vertex decomposable}\label{sec: not VD}

The goal of this section is to prove that
$\ind(G_s)$ is not vertex decomposable for $s \geq 4$.  Recall that the \textit{$h$-vector} of a $(d-1)$-dimensional simplicial complex $\Delta$ is defined to be the sequence $h_0,\ldots,h_d$ in which
\begin{equation}\label{hveceqn}
h_k=\sum_{i=0}^k(-1)^{k-i}\binom{d-i}{k-i}f_{i-1},
\end{equation}
where $f_i$ is the number of $i$-dimensional faces of $\Delta$ (and $f_{-1}=1$).  

We employ the following strategy.   For any $s \geq 4$ with 
$s \neq 5$, we show that for 
all $v \in V(G_s)$, the last entry of the $h$-vector of 
$\del_{\ind(G_s)}(v)=\ind(G_s \setminus v)$ is negative.  This
means that $\del_{\ind(G_s)}(v)$ cannot be Cohen-Macaulay by the 
following lemma:
\begin{lemma}[\protect{\cite{MR1215335}}]\label{hvecneg}
    The entries of the $h$-vector of a Cohen-Macaulay simplicial complex are non-negative.  
\end{lemma}
\noindent
Since all vertex decomposable simplicial complexes
are Cohen-Macaulay, our result on the $h$-vector would imply
that there is no vertex 
$v$ of $\ind(G_s)$ such that $\del_{\ind(G_s)}(v)$ is vertex decomposable,
and consequently, $\ind(G_s)$ cannot be vertex decomposable.
When $s=5$, the $h$-vector of $\del_{\ind(G_s)}(v)$ has no negative
entry, but the failure of vertex decomposability was verified in \cite{MR3739053} by a computation
in {\it Macaulay2}.

Given a graph $G$, let $d = \dim(\ind(G))+1$ (the size of a maximum independent set in $G$). 
The top entry of the $h$-vector of $\ind(G)$ may be computed from the reduced Euler characteristic of $\ind(G)$.  Setting $k=d$ in \eqref{hveceqn}, we see that 
\[
h_d(\ind(G))=(-1)^{d-1}\tilde\chi(\ind(G)).
\]
The Euler characteristic is related to the independence polynomial $I(G,x)$ of $G$ in a natural way.  Recall that the \textit{independence polynomial} $I(G,x)$ of a graph $G$ is the polynomial
\[
I(G,x)=\sum_{S \in \ind(G)}x^{|S|}.
\] 
Evaluating $I(G,x)$ at $x=-1$ yields the negative reduced Euler characteristic of $\ind(G)$, and it follows that
\begin{equation}\label{eq: h_d}
h_d(\ind(G))=(-1)^dI(G,-1).
\end{equation}
Since $G_s$ is a circulant graph, it is vertex transitive, that is, 
for any two vertices $u$ and $v$, there is a graph automorphism mapping 
$u$ to $v$. 
The following lemma will allow us to compute $h_s(\ind(G_s \setminus v))$ by computing $I(G_s,x)$.  

\begin{lemma}\label{4slem}
    Let $G_s$ with $s \geq 1$ with independence polynomial
    $I(G_s,x)$.  For any vertex $v$ of $G_s$, we have
    \[
    I(G_s \setminus v,x)=I(G_s,x)-\dfrac{x}{4s}I'(G_s,x),
    \]
    where $I'(G_s,x)$ is the derivative of $I(G_s,x)$ with respect to $x$.  
\end{lemma}

\begin{proof}
    The graph $G_s$ is vertex transitive and has $4s$ vertices. 
    The formula then follows from \cite[Corollary 4.2]{G1992} which
    holds for all vertex transitive graphs.
\end{proof}

We now work towards computing the independence polynomial 
of $G_s$.  We will use a special case of the transfer matrix
method which is described in \cite[Section 4.7]{Stanley-EC1}.   Our
approach is similar to methods used in \cite{dB2026,Calkin1998,H2026}.
The rough idea is to divide $G_s$ into ``slices'', and use a matrix
(the so-called transfer matrix) to capture how the ``slices'' 
can be joined together.  In our case, the last slice will join back
up to the first slice and will also take into account that there is a 
twist when we join the first and last slices.

Since this method does not seem widely known, we
explain this approach in the case of $G_s$. A slice of our 
$G_s$ will be $R_k$, the $k$-th row.   From Figure \ref{fig. Gs in grid}, we then have $s$ slices.  Each slice
is a $K_4$.   A $K_4$ on the vertex set $\{0,1,2,3\}$ will have 
five independent sets, namely, $\emptyset$, $\{0\}$, $\{1\}$, $\{2\}$, 
and $\{3\}$.   Our transfer matrix $T_k$ from
$R_{k}$ to $R_{k+1}$ is
a $5 \times 5$ matrix indexed by the independent sets in each slice.
The independent sets of $R_k$ are $\{\emptyset, \{k\},\{s+k\},
\{2s+k\}, \{3s+k\}\}$ and for $R_{k+1}$ the independent
sets are  $\{\emptyset, \{k+1\},\{s+k+1\},
\{2s+k+1\}, \{3s+k+1\}\}$.
Then we define
$$(T_k)_{A,B} = \begin{cases}
    x^{|B|} & \mbox{$A \cup B$ is an independent set of $R_{k} \cup R_{k+1}$}\\
    0 & \mbox{otherwise}
\end{cases}
$$
Note that in the above definition, we assume that $A$ is an independent
set of $R_k$ and $B$ is an independent set of $R_{k+1}$.  
As an example, $(T_k)_{\{s+k\},\{s+k+1\}} = 0$, since $\{s+k,s+k+1\}$ is an edge
of $R_k \cup R_{k+1}$.   On the other hand, 
$(T_k)_{\{s+k\},\emptyset} = x^{|\emptyset|} =1$, since $\{s+k\} \cup \emptyset$
is an independent set of $R_k \cup R_{k+1}$.
So,
for $k=0,\ldots,s-2$, we have 
$$T_k = T = \begin{bmatrix}
    1 & x & x & x & x \\
    1 & 0 & x & x & x \\
    1 & x & 0 & x & x \\
    1 & x & x & 0 & x \\
    1 & x & x & x & 0
\end{bmatrix}.$$
The transfer matrix from $R_{s-1}$ back to the first slice $R_0$ is given by
$$R = \begin{bmatrix}
 1 & x & x & x & x \\
    1 & x & 0 & x & x \\
    1 & x & x & 0 & x \\
    1 & x & x & x & 0 \\
    1 & 0 & x & x & x
\end{bmatrix}.$$

Via analyzing the trace of a matrix which encodes local state transitions (i.e., transitions from one state to an adjacent legal state based on some kind of ruleset), one can convert counting problems into a linear algebra
problem. In particular,  $I(G_s,x)$ can
be expressed as the trace of the product of the above transfer matrices,
as shown in the next lemma.  While this result
is specialized to $G_s$, it may be extended  to any
graph built from slices.

\begin{lemma}\label{traceisind}
Fix an integer $s \geq 2$ and set
\[
T=\begin{bmatrix}
    1&x&x&x&x\\1&0&x&x&x\\1&x&0&x&x\\1&x&x&0&x\\1&x&x&x&0
\end{bmatrix}
\hspace{5mm}\text{and}\hspace{5mm}
R=\begin{bmatrix}
    1&x&x&x&x\\
    1&x&0&x&x\\
    1&x&x&0&x\\
    1&x&x&x&0\\
    1&0&x&x&x
\end{bmatrix}.
\]
Then the trace of $T^{s-1}R$ is the independence polynomial of $G_s$, that
is $$\tr(T^{s-1}R)=I(G_s,x).$$  
\end{lemma}

\begin{proof}
View $G_s$ as in Figure~\ref{fig. Gs in grid}, and since
$s \geq 2$, we have at least two rows. Since each row is a copy of $K_4$, an independent set $S$ of $G_s$ contains at most one vertex of each $K_4$ row.  Encode $S$ as $(v_0,\dots,v_{s-1})\in\{u,0,1,2,3\}^s$, where $v_i=a$ if $i+sa\in S$ and
$v_i=u$ if $S$ does not include a vertex in the $i$th $K_4$ row.  By definition of $G_s$, there is a bijection between independent sets of $G_s$ and sequences satisfying
\begin{enumerate}
  \item $v_i\neq v_{i+1}$ whenever $v_i,v_{i+1} \neq u$, for
             $0\le i\le s-2$;
  \item $v_0\neq v_{s-1}+1$ whenever $v_0,v_{s-1} \neq u$.
\end{enumerate}
Index the rows and columns of $T$ and $R$ using $u,0,1,2,3$ (in this order).  Note that this is the same as our earlier discussion where 
we indexed the rows and columns by the independent sets of $K_4$, but we
are now using the same labeling across all matrices, and we 
use $u$ instead of $\emptyset$.
Then, 
\[
  \tr(T^{s-1}R)=\sum_{(v_0,\dots,v_{s-1}) \in \{u,0,1,2,3\}^s}
  T_{v_0,v_1}T_{v_1,v_2}\cdots T_{v_{s-2},v_{s-1}}R_{v_{s-1},v_0},
\]
where $T_{i,j}$ (respectively $R_{i,j}$) is the $(i,j)$-entry of $T$ (respectively $R$).  A factor $T_{v_i,v_{i+1}}$ equals 0 precisely when the first condition above fails at $i$, and $R_{v_{s-1},v_0}=0$ precisely when the second condition above fails.  Otherwise, each factor equals $x$ if its column index is not $u$ and $1$ if its column index is $u$.  Since every $v_i$ is the column index of exactly one factor, each nonzero term equals $x^{|\{i\mid\,v_i\neq u\}|}$. Thus,
\[
  \tr(T^{s-1}R)=\sum_{S \in \ind(G_s)}x^{|S|}=I(G_s,x),
\]
where the second equality is just the definition of $I(G_s,x)$.  
\end{proof}

\begin{example}
    Let $s=3$, so that $G_s$ is the left-most graph in Figure \ref{fig: Gs_grid}.  It is straightforward to compute by hand that $I(G_3,x)=1+12x+36x^2+28x^3$: there is one empty independent set; 12 singleton independent sets; 36 size-two independent sets, coming from a choice of one of three rows $R_k$, from which one vertex $v$ from four is chosen, and then a choice from $R_{k+1}$ of one from three vertices not adjacent to $v$; and 28 independent sets of size three, coming from a choice of one vertex $v_1$ from four vertices in $R_0$, followed by a choice of one vertex $v_2$ from three vertices in $R_1$, followed by a choice of either one or two vertices in $R_2$, depending on whether or not $v_1$ and $v_2$ are adjacent to the same vertex in $R_2$.  This calculation matches the coefficients of the trace of $T^2R$:
    \begin{align*}
    \tr\left(T^2R\right)&=\tr\left(\begin{bmatrix}
        1+4x&x+3x^2&x+3x^2&x+3x^2&x+3x^2\\
        1+3x&x+3x^2&x+2x^2&x+2x^2&x+2x^2\\
        1+3x&x+2x^2&x+3x^2&x+2x^2&x+2x^2\\
        1+3x&x+2x^2&x+2x^2&x+3x^2&x+2x^2\\
        1+3x&x+2x^2&x+2x^2&x+2x^2&x+3x^2
    \end{bmatrix}\begin{bmatrix}
    1&x&x&x&x\\
    1&x&0&x&x\\
    1&x&x&0&x\\
    1&x&x&x&0\\
    1&0&x&x&x
\end{bmatrix}\right)\\
&=1+4x+4(x+3x^2)+4(x+3x^2+x^2+3x^3+2x^2+4x^3)\\
&=1+12x+36x^2+28x^3.
    \end{align*}
\end{example}

In light of Lemma \ref{traceisind}, we focus on computing
the trace of $T^{s-1}R$. Viewing $T^{s-1}R$ as a linear operator,
we split it as the sum of traces on $T^{s-1}R$-invariant subspaces of 
$\mathbb{C}^5$.  

\begin{lemma}\label{invariantsubspaces}
Fix $s \geq 2$, and let $T$ and $R$ be as in Lemma \ref{traceisind}.
The subspaces $$U=\left\{ (a,b,b,b,b)^T \mid a,b \in \mathbb{C}\right\}$$ and $$V=\left\{(0,b_1,b_2,b_3,b_4)^T \mid b_i \in \mathbb{C} \text{ and } \sum b_i=0\right\}$$ are $T$ and $R$ invariant subspaces of $\mathbb{C}^5$.
Thus they are also $T^{s-1}R$ invariant subspaces.
Furthermore, $U \oplus V=\mathbb{C}^5$.  
\end{lemma}

\begin{proof}
    A direct computation will show that $U$ and $V$ are invariant
    under $T$ and $R$.  Consequently, these two subspaces
    are invariant under $T^{s-1}R$.  Additionally, a straightforward check
    will show that  $U \oplus V = \mathbb{C}^5$.
\end{proof}

We can compute $\tr(T^{s-1}R)$ by analyzing the actions of $T$ and $R$ on the subspaces $U$ and $V$ from Lemma~\ref{invariantsubspaces}.    In particular, we derive the
following formula for the trace of $T^{s-1}R$.

\begin{theorem}\label{recurrence}
With the hypotheses and notation as in Lemma \ref{invariantsubspaces},
we have 
$$\tr(T^{s-1}R)=P_s(x)-(-x)^s,$$ where $P_s(x)=(1+3x)P_{s-1}(x)+xP_{s-2}(x)$ with $P_0(x)=2$ and $P_1(x)=1+3x$.  
\end{theorem}

\begin{proof}
Because of Lemma~\ref{invariantsubspaces}, we have 
$$\tr(T^{s-1}R)=\tr(T^{s-1}R\vert_U)+\tr(T^{s-1}R\vert_V).$$  
We thus need to compute the trace of $T^{s-1}R$ on each invariant
subspace.

    Identify $U$ with $\mathbb{C}^2$ with the standard basis.  Both $R$ and $T$ act on $U$ by multiplication by
    \[
    M=\begin{bmatrix}
        1&4x\\1&3x
    \end{bmatrix},
    \]
    the trace of which is $1+3x$.  The characteristic polynomial of $M$ is
    \[
    \det(\lambda I-M)=(\lambda-1)(\lambda-3x)-4x=\lambda^2-(1+3x)\lambda-x,
    \]
    and by the Cayley-Hamilton theorem,
    \[
    M^2=(1+3x)M+xI.
    \]
    Hence,
    \[
    M^s=(1+3x)M^{s-1}+xM^{s-2}.
    \]
    Set $P_s(x)=\tr(M^s)=\tr(T^{s-1}R\vert_U)$.  We have
    \[
    P_s(x)=(1+3x)P_{s-1}(x)+xP_{s-2}(x).  
    \]

    We now compute $\tr(T^{s-1}R \vert_V)$.  Identify $V$ with the 3-dimensional subspace of $\mathbb{C}^4$ with basis
    \[
    \left\{\vec{v_1}=\begin{bmatrix}
        1\\-1\\0\\0
    \end{bmatrix},\vec{v_2}=\begin{bmatrix}
        0\\1\\-1\\0
    \end{bmatrix},\vec{v_3}=\begin{bmatrix}
        0\\0\\1\\-1
    \end{bmatrix}\right\}.
    \]
    One computes that $R\vert_V\vec{v}_1=x(\vec{v}_1+\vec{v}_2+\vec{v}_3)$, $R\vert_V\vec{v}_2=-x\vec{v}_1$, and $R\vert_V\vec{v}_3=-x\vec{v}_2$.  Thus, the matrix $R$ acts on $\vec{v}_1,\vec{v}_2,\vec{v}_3$ via the action of the matrix
    \[
    \begin{bmatrix}
        x&-x&0\\x&0&-x\\x&0&0
    \end{bmatrix},
    \]
    the trace of which is $x$.    

    Similarly, we observe that 
    $T\vert_V\vec{v}_1=-x\vec{v}_1$, $T\vert_V\vec{v}_2=-x\vec{v}_2$, and $T\vert_V\vec{v}_3=-x\vec{v}_3$.  Thus, for any vector
    $\vec{v} \in V$, $T\vec{v} = (-x)\vec{v}$.  
    Thus $T^{s-1}R\vert_V = (-x)^{s-1}R\vert_V$.  Thus
it follows that 
$$\tr(T^{s-1}R\vert_V)=(-x)^{s-1}x=(-1)^{s-1}x^s=-(-x)^s.$$

Now putting the pieces together gives $\tr(T^{s-1}R)=P_s(x)-(-x)^s$, where $P_s(x)=(1+3x)P_{s-1}(x)+xP_{s-2}(x)$.   
\end{proof}

We are now ready to compute the top entry of the $h$-vector of 
${\rm Ind}(G_s \setminus v)$.  

\begin{theorem}\label{hvec}
Fix an integer $s \geq 2$.  For any vertex $v$ of $G_s$,
the entry $h_s$ of the $h$-vector of $\ind(G_s \setminus v)$ satisfies
$$
h_s = 
\begin{cases}
\frac{5-s}{2} & \mbox{if $s$ is odd} \\ 
\frac{2-s}{2} & \mbox{if $s$ is even.} 
\end{cases}$$
Consequently, $h_s$ is negative if $s=4$ or $s \geq 6$.
\end{theorem}

\begin{proof}
Since the graph $G_s$ is vertex transitive, all the graphs
$G_s \setminus v$ are isomorphic.  
    Since $\dim({\rm Ind}(G_s \setminus v)) = s-1$, it follows
    by \eqref{eq: h_d} and Lemma \ref{4slem} that 
    $$h_s({\rm Ind}(G_s \setminus v)) = (-1)^s[I(G_s,-1)+\frac{1}{4s}I'(G_s,-1)]. $$
    
    From the recurrence $P_s(x)=(1+3x)P_{s-1}(x)+xP_{s-2}(x)$ of  Theorem~\ref{recurrence} at $x=-1$, we get 
    \begin{align*}
        P_s(-1)&=(-2)P_{s-1}(-1)-P_{s-2}(-1).
    \end{align*}
Now, $P_0(-1)=2$ and $P_1(-1)=(1+3(-1))=-2$, so that $P_2(-1)=-2(-2)-2=2$.  Also, $P_3(-1)=(-2)2+2=-2$, and we see that
$
P_s(-1)=2(-1)^s.$
So, $$I(G_s,-1)=2(-1)^s-1.$$  

Next, we compute $I'(G_s,-1)$.  Consider
\begin{align*}
P'_s(x)&=3P_{s-1}(x)+(1+3x)P'_{s-1}(x)+P_{s-2}(x)+xP'_{s-2}(x).
\end{align*}
At $x=-1$, we have
\begin{align*}
P'_s(-1)&=6(-1)^{s-1}+(1+3(-1))P'_{s-1}(-1)+2(-1)^{s-2}-P_{s-2}'(-1)\\
&=4(-1)^{s-1}-2P'_{s-1}(-1)-P_{s-2}'(-1).
\end{align*}
We claim that $P'_s(-1)=(-1)^{s-1}s(2s+1)$.  We proceed
by induction. When $s=0,1$, the claim is verified directly
since $P'_0(-1)=0$ and $P'_1(-1)=3$.  For $s>1$, induction
then implies
\begin{align*}
    P'_s(-1)&=4(-1)^{s-1}-2P'_{s-1}(-1)-P_{s-2}'(-1)\\
    &=4(-1)^{s-1}-2[(-1)^s(s-1)(2(s-1)+1)]-[(-1)^{s-1}(s-2)(2(s-2)+1)]\\
    &=(-1)^{s-1}[4+2(s-1)(2s-1)-(s-2)(2s-3)]\\
    &=(-1)^{s-1}(2s^2+s) =(-1)^{s-1}s(2s+1).  
\end{align*}
Using the fact that the derivative of $(-x)^s$ is $-s(-x)^{s-1}$ now implies
\[
I'(G_s,-1)=(-1)^{s-1}s(2s+1)+s.  
\]
We thus have 
\begin{eqnarray*}
h_s({\rm Ind}(G_s \setminus v)) &=& (-1)^{s}[(2(-1)^s-1) + \frac{1}{4s}((-1)^{s-1}s(2s+1)+s)] \\
&=& \frac{4(2(-1)^{2s}-(-1)^s)+(-1)^{2s-1}(2s+1)+(-1)^s}{4}.
\end{eqnarray*}
When $s$ is even, then this is equal to
\begin{eqnarray*}
    h_s({\rm Ind}(G_s \setminus v)) &=&  
    \frac{4(2-1)-1(2s+1)+1}{4} = \frac{2-s}{2},
\end{eqnarray*}
and when $s$ is odd, we have
\begin{eqnarray*}
    h_s({\rm Ind}(G_s \setminus v)) &=&  
    \frac{4(2+1)-1(2s+1)-1}{4} = \frac{5-s}{2}.
\end{eqnarray*}
The conclusion now follows.
\end{proof}

We now come to our first main result.

\begin{corollary}\label{notVD}
    The independence complex $\ind(G_s)$ is not vertex decomposable for $s \geq 4$.  
\end{corollary}

\begin{proof}
The case $s=5$ is verified computationally in \cite{MR3739053}.   
By Theorem~\ref{hvec},  $\ind(G_s \setminus v)$ is not vertex decomposable for  $s=4$ or $s\geq 6$, since vertex decomposable complexes are Cohen-Macaulay and thus have non-negative $h$-vectors by Lemma~\ref{hvecneg}.  It follows that $\ind(G_s)$ has no shedding vertex, and thus it is not vertex decomposable for $s \geq 6$ and $s=4$.    
\end{proof}

\section{Shellability of \texorpdfstring{$\ind(G_s)$}{Ind(Gs)}}\label{sec. shellable}

In this section, we show that $\ind(G_s)$ is shellable for all $s \geq 1$.
The construction of the shelling order is motivated by the greedy procedure discussed in Conjecture~\ref{Conj: Greedy order is a shelling}.
As before, identify the facets of $\ind(G_s)$ with the words
$$
\calF_s = \Set{f_0\cdots f_{s-1} \in \ZZ_4^s}{f_i \neq f_{i+1}\text{ for } 0 \leq i < s-1, f_0 \neq f_{s-1}+1}.
$$
All color arithmetic is modulo four. 

Recall a pure simplicial complex $\Delta$ of dimension $d-1$ with facets $F_1,\dots,F_m$ is \emph{shellable} if there is a total order on the facets in a way that for all $2 \leq i \leq m$ and $j < i$ with $|F_i \cap F_j| < d-1$, there exists an index $k < i$ such that 
$$
F_i\cap F_j \subset F_i \cap F_k, \qquad |F_i \cap F_k| = d-1.
$$
We call $F_k$ a \emph{ridge witness} of $F_i$, and call 
such a total order on the facets a \emph{shelling} of $\Delta$.

\subsection{Independence complex of \texorpdfstring{$K_4 \square P_s$}{K\_4 □ P\_s}}\label{subsec: ind comp of K_4 times P_s}

Before exploring the shelling order of $\ind(G_s)$, we look at the independence complex of a closely related graph, $K_4 \square P_s$, the Cartesian product of $K_4$ and $P_s$.

\begin{figure}[htbp]
    \centering
    \includegraphics[width=0.35\linewidth]{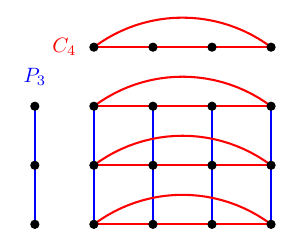}
    \caption{
    The Cartesian product $\textcolor{blue}{P_3} \square \textcolor{red}{C_4}$}
    \label{fig: P3 times P4}
\end{figure}

Define the \emph{(Cartesian) product} of graphs 
$G$ and $H$ to be the graph $G \square H$ where the 
vertex set is $V(G) \times V(H)$ with the edges
\begin{align*}
    E(G \square H) =& \Set{\set{(u,v),(u',v')}}{v = v',\ \set{u,u'} \in E(G)}\\
    & \cup \Set{\set{(u,v),(u',v')}}{u = u',\ \set{v,v'} \in E(H)}.
\end{align*}
For example, Figure~\ref{fig: P3 times P4} displays the product $P_3 \square C_4$ where $P_3$ is a path on 3 vertices and $C_4$ is a cycle on 4 vertices.

Consider the graph $G_s$ for $s \geq 3$.
Looking at Figure~\ref{fig. Gs in grid}, once you delete the vertices in row $R_{s-1}$, 
that is, the vertices $s-1$, $2s-1$, $3s-1$, and $4s-1$, 
then the resulting graph is $K_4 \square P_{s-1}$.

Writing the facets of $\ind(K_4 \square P_{s})$ as words, we can write 
$$
\calF(\ind(K_4 \square P_{s})) = \Set{f_0f_1\dots f_{s-1}}{f_i \in \ZZ_4, f_i \neq f_{i+1} \text{ for } 0 \leq i \leq s-2}.
$$
Notice that the facets of $\ind(K_4 \square P_{s})$ are the words satisfying the properness, but not the  closing condition of Lemma~\ref{lem. char of facets}.

We show that $\ind(K_4 \square P_s)$ is shellable for all $s \geq 1$.
First, we define the \emph{contextual lexicographic order}.
Call 0,1 the \emph{low colors} and 2,3 the \emph{high colors}, and put
$$
O(a) = \begin{cases}
    \set{2,3} & a \in \set{0,1}\\
    \set{0,1} & a \in \set{2,3}
\end{cases}.
$$
The first two colors form the \emph{preferred pair} $O(a)$.  
For a word $w = w_0\cdots w_r$ and initial color $q$, define its \emph{contextual rank sequence} $D(w;q)$ by reading $w$ from left to right, starting with previous color $q$, and recording the rank of each color in the following preference order:

\begin{equation}
\begin{array}{c|c}
\text{previous color} & \text{colors in increasing rank}\\ \hline
0\text{ or }1 & 2,3,0,1\\
2\text{ or }3 & 0,1,2,3
\end{array}
\label{tab: context color-ranking}
\end{equation}

Ranks start at zero. 
After each color is read, it becomes the previous color for the next step. 
The initial color $q$ determines only the preference order for the first entry; it need not occur in $w$. 
When the previous color is $a$, the two preferred colors form the pair $O(a)$. 
The empty word has the empty rank sequence.
For example, $D(2310;3) = (2,3,1,2)$.  To see why, we
are using $3$ as our initial color.  By \eqref{tab: context color-ranking}, we order our colors as $0,1,2,3$.  We then
look at the first entry of our tuple $2310$.   In our
list of colors $0,1,2,3$, the value of $2$ appears in entry 
$2$ (we are counting from $0$).  So this $2$ gives
the first entry of our tuple $(2,3,1,2)$. We now repeat this 
process, using the fact that $2$ is now
used to sort  the colors. The table below describes all the steps; in
particular, the last column gives the entries of $D(2310;3)$.

\begin{center}
\small
\renewcommand{\arraystretch}{1.15}
\begin{tabular}{@{}ccccc@{}}
\toprule
Index&Current color&Previous color&Preference order&Rank\\
\midrule
$0$&$2$&$3$ (initial)&$0,1,2,3$&$2$\\
$1$&$3$&$2$&$0,1,2,3$&$3$\\
$2$&$1$&$3$&$0,1,2,3$&$1$\\
$3$&$0$&$1$&$2,3,0,1$&$2$\\
\bottomrule
\end{tabular}
\end{center}

For words $u$ and $w$ and a fixed initial color $q$, define the \emph{contextual lexicographic order} $\prec_{c,q}$ to
be
$$
u\prec_{c,q}w
\quad\Longleftrightarrow\quad
D(u;q)<_{\mathrm{lex}}D(w;q)
$$
where $\lex$ is the usual lexicographic order.
For fixed $q$, the rank sequence uniquely determines the word.
Thus, $\prec_{c,q}$ is a total order on words of any fixed length.

The order $\prec_{c,0}$ is a shelling for $\ind(K_4 \square P_s)$ which can be proved by adapting the proof of Lemma~\ref{lem: path coloring} in the Appendix.

\begin{proposition}\label{prop. K_4 P_s is shellable}
    For $s \geq 1$, the order $\prec_{c,0}$ is a shelling for $\ind(K_4 \square P_s)$
\end{proposition}

\begin{remark}\label{rmk: K_4 P_s is 4-coloring of P_s}
    The facets of $\ind(K_4 \square P_s)$ can be viewed as a set of proper 4-colorings (the set of colors being $\ZZ_4$) of the path $P_s$ which is why Proposition~\ref{prop. K_4 P_s is shellable} can be proved using Lemma~\ref{lem: path coloring}.
    This assertion is used throughout the section.
\end{remark}

Unfortunately, the contextual lexicographic order does not serve as a shelling of $\ind(G_s)$.
But, a ``greedy version" of $\prec_{c,q}$ seems to have a better chance to be a shelling for $\ind(G_s)$.

Let $s \geq 3$, and set $\ell = s-1$.
First, index the facets of $\ind(K_4 \square P_{s-1})$ according to the shelling order $\prec_{c,0}$ from Proposition~\ref{prop. K_4 P_s is shellable}:
$$
\mathcal{F}\bigl(\ind(K_4 \square P_{s-1})\bigr) = \{F_1,F_2,\dots,F_m\},
$$
where $F_1 \prec_{c,0} F_2 \prec_{c,0} \cdots \prec_{c,0} F_m$.
Every facet of $\ind(G_s)$ can be written uniquely as a word $F_ir$,
where $F_i\in\mathcal{F}\bigl(\ind(K_4\square P_{s-1})\bigr)$ and $r\in \ZZ_4$ satisfying the properness and the closing condition of Lemma \ref{lem. char of facets}.
Next, we define the \emph{tie-breaker order} $<_t$ on $\mathcal{F}(\ind(G_s))$. 
For $F=F_ir$ and $F'=F_jr'$, set
$F<_t F'$ if and only if either $i<j$, or $i=j$ and $\tau(r)< \tau(r')$, where $\tau$ is a function $\tau: \ZZ_4 \to \ZZ_4$ given by $\tau(x) = x+1$. 

Next, for a set $S \subseteq\mathcal{F}(\ind(G_s))$, define the \emph{available set} of $S$ by
$$
A(S)
=
\Set{
F\in\mathcal{F}(\ind(G_s))\setminus S
}{
\begin{array}{c}
\text{for every }F'\in S,\text{ there exists }F''\in S
\text{ such that}\\[1mm]
F'\cap F\subseteq F''\cap F
\quad\text{and}\quad
|F''\cap F|=|F|-1
\end{array}
}.
$$
We adopt the convention $A(\emptyset)=\mathcal{F}(\ind(G_s))$.
We now define an ordering $<_G$ on $\mathcal{F}(\ind(G_s))$ recursively in a \emph{greedy lexicographical} fashion.
Let $S_0=\emptyset$.
For each $k\geq 0$, let $F'_{k+1}$ be the $<_t$-smallest element of $A(S_k)$, and set $S_{k+1} = S_k\cup\{F'_{k+1}\}$.
Thus, if $m'=\left|\mathcal{F}(\ind(G_s))\right|$, the resulting ordering of the facets in $\ind(G_s)$ is
$F'_1<_G F'_2<_G\cdots<_G F'_{m'}$.

One can show that the orders $<_G$ and $<_t$ are identical for the first half of the facets of $G_s$, which are the facets beginning with either 2 or 3.
But it is not so easy to show that this greedy order indeed terminates without getting stuck in the remaining facets; in other words, show that $A(S_k) \neq \emptyset$ for all $k < |\calF(G_s)|$.
We conjecture that this greedy order $<_G$ is indeed a shelling order of $\ind(G_s)$.

\begin{conj}\label{Conj: Greedy order is a shelling}
For $s \geq 3$, the greedy order $<_G$ is a total order of $\calF_s$ and is a shelling of $\ind(G_s)$.
\end{conj} 

This conjecture has been computationally verified for $3 \leq s \leq 15$.

\subsection{The blocks}\label{sec: blocks}
In this section, we present a shelling order of $\ind(G_s)$ which is based on Conjecture~\ref{Conj: Greedy order is a shelling}.
The idea behind this shelling is to first order the facets of $\ind(G_s)$ which begin with either 2 or 3 by $<_G$ ($<_t$), then find sets (blocks) of facets that can be appended afterwards which do not violate the shelling criterion.
These blocks were found by a massive computation of ChatGPT-5.6 Sol which would have been almost impossible to find without its help.  Indeed, the results 
of this section and the Appendix highlight
that AI tools  can help us to
discover new ways to order facets in order to
shell a simplicial complex.

Throughout this subsection, we will consider the facets in $\calF_3$ and $\calF_4$ as an example, and let $w = w_0w_1\cdots w_{s-1} \in \calF_s$.
For $s\ge1$, set 
$$H_s=\Set{f\in\calF_s}{f_0\in\set{0,1},\ f_{s-1}\in\set{1,2}},$$ that is, those words that 
start with $0$ or $1$ and end with either $1$ or $2$.
We then define
$$
B_s^{(0)}=\calF_s\setminus H_s, \quad B_s^{(1)}=\Set{f\in H_s}{f_1=1-f_0}.
$$
If $w \in B_s^{(0)}$, then either $w_0 \in \set{2,3}$, or $w_0 = 0$ and $w_{s-1} = 0$, or $w_0 = 1$ and $w_{s-1} = 3$; for a low color $a$, setting $d_a = 3a$, if $w \in B_s^{(0)}$ with $w_0 = a$, then $(w_0,w_{s-1}) = (a,d_a)$.
If $w \in B_s^{(1)}$, then $w_1 = 1-w_0$ with $w_0 \in \set{0,1}$ and $w_{s-1} \in \set{1,2}$.
In other words, for a low color $w_0$, $w_1$ must be the other low color in $B_s^{(1)}$.
For $\calF_3$, we have
\begin{align*}
    B_3^{(0)} = \{&203,202,213,210,212,230,232,\\
    &303,301,313,310,323,320,321,\\
    &020,030,010,123,103\}\\
    B_3^{(1)} = \{&102,012,101\}.
\end{align*}
For $\calF_4$, we have
\begin{align*}
    B_4^{(0)} = \{&2023, 2020, 2030, 2032, 2013, 2010, 2012, 2123, 2120, 2130,\\
    &2132, 2103, 2102, 2303, 2302, 2313, 2310, 2312, 2323, 2320,\\
    &3023, 3020, 3021, 3030, 3031, 3013, 3010, 3123, 3120, 3121,\\
    &3130, 3131, 3103, 3101, 3203, 3201, 3213, 3210, 3230, 3231,\\
    &0210, 0230, 0310, 0320, 0120, 0130,\\
    &1203, 1213, 1303, 1313, 1323, 1023, 1013\}\\
    B_4^{(1)} = \{&0121, 1012, 0131, 0101, 1032, 0102, 1031, 1021, 0132\}.   
\end{align*}
For $a \in \set{0,1}$, define
\begin{align*}
    U_a &= \Set{f \in H_s}{(f_0,f_1) = (a,a+2), (f_2,f_{s-1}) \neq (1-a,2-a)},\\
    V_a &= \Set{f \in H_s}{(f_0,f_1,f_{s-1}) = (a,3-a,a+1), f_2 \neq a}.
\end{align*}
The sets $U_a$ and $V_a$ contain the facets whose first color is low, and the second color is high, with some extra conditions on $f_2$ and $f_{s-1}$.
For $s \ge 3$, define
$$
B_s^{(2)} = U_0 \cup U_1 \cup V_0 \cup V_1.
$$
Since the sets $U_a$ and $V_a$ are in $H_s$, if $w \in H_s$ with $w_0 = a$, then $w_{s-1} \in \set{a+1,2-a}$. 
So, the conditions for the third color $f_2$ and the last color $f_{s-1}$ for the facet $f$ in $U_a$ or $V_a$ can be described as in Table~\ref{tab: Ua Va table}.
In the table, $\overline{a} = 1-a$.
\begin{table}[ht]
    \centering
\begin{tabular}{c|c|c|c}
    family & $(f_0,f_1)$ & $f_{s-1}$ & additional condition \\
    \hline
    $U_a$ & $(a,a+2)$ & $a+1$ & none\\ 
    $U_a$ & $(a,a+2)$ & $2-a$ & $f_2 \neq \bar{a}$\\ 
    $V_a$ & $(a,3-a)$ & $a+1$ & $f_2 \neq a$\\ 
\end{tabular}
    \caption{Endpoint and $f_2$ conditions for $U_a$ and $V_a$}
    \label{tab: Ua Va table}
\end{table}

For example, we have
\begin{align*}
    B_3^{(2)} = \{&\underbrace{021}_{U_0}, \underbrace{132,131}_{U_1},\underbrace{031}_{V_0}\} \tag{$V_1 = \emptyset$ for $s = 3$}\\
    B_4^{(2)} = \{&\underbrace{0231,0232,0201,0202}_{U_0}, \underbrace{1312,1321,1302}_{U_1}, \underbrace{0321}_{V_0}, \underbrace{1202,1232}_{V_1}\}.
\end{align*}

Note that these three blocks $B_s^{(0)},B_s^{(1)},$ and $B_s^{(2)}$ are pairwise disjoint. 
However, these three blocks do not contain all facets of $\calF_s$ yet; the remaining facets are $f \in H_s$ with high second color which satisfy neither of the defining conditions for the membership in $U_{f_0}$ or $V_{f_0}$.
Later, we will describe these remaining facets recursively using the facets of $\calF_{s-2}$.
For now, we first describe a shelling order for the facets in these three blocks.

We first order the facets of $B_s^{(0)}$, followed by those of $B_s^{(1)}$, and then those of $B_s^{(2)}$.
It remains to order the facets within each block so that the resulting order is a shelling.
For $i = 0,1,2$, our goal is to define a ``key" $K_s^{(i)}$ for each facet in $B_s^{(i)}$. 
We will order the facets in $B_s^{(i)}$ lexicographically by comparing the key $K_s^{(i)}$.

For $f \in B_s^{(0)}$, define
$$
K_s^{(0)}(f) = (D(f_0\cdots f_{s-2};0),\tau(f_{s-1})).
$$
In particular, the facets in $B_s^{(0)}$ are ordered exactly like the greedy shelling $<_G$ in Conjecture~\ref{Conj: Greedy order is a shelling}.
The facets displayed in $B_3^{(0)}$ and $B_4^{(0)}$ are already ordered lexicographically under $K_s^{(0)}$.

For the blocks $B_s^{(1)}$ and $B_s^{(2)}$, the keys were constructed to view their facets as a proper 4-coloring of a path with restrictions on its end points just like Lemma~\ref{lem: path coloring}.
Moving forward, let $a \in \set{0,1}$, let $\bar{a} = 1-a$ (the other low color besides $a$) and $d_a = 3a$. 
Also, write $\ell = s -1$.

For $a \in \set{0,1}$, working $\mod{4}$, define
$$
r_a(x)=
\begin{cases}
x,&a=0,\\
3-x,&a=1,
\end{cases}
\qquad
\rho_a(x) = \begin{cases}
2x + 1 + a & x \in \set{0,1},\\
2x -2 - a & x \in \set{2,3}.
\end{cases}
$$
These permutations act entrywise on words.
Also, define
$$
\varepsilon(f)=
\begin{cases}
0,&f_{s-1}=f_0+1,\\
1,&f_{s-1}=2-f_0
\end{cases}
\ \ \ (\text{for } f \in H_s).
$$

Order the facets in $B_s^{(1)}$ and $B_s^{(2)}$ lexicographically by the keys
\begin{align*}
K_s^{(1)}(f)
  &=\bigl(D(r_{f_0}(f_{s-1}f_{s-2}\cdots f_2);3),\,f_0\bigr),\\
K_s^{(2)}(f)
  &=\bigl(D(\rho_{f_0}(f_1f_2\cdots f_{s-2});0),\,
       \varepsilon(f)\bigr).    
\end{align*}
While further details are given below, informally what
the ``keys'' are doing are taking a facet in 
either $B_s^{(1)}$ or $B_s^{(2)}$, rearranging the 
order according to the functions $r_a$ or $\rho_a$. 
Then $K_s^{(i)}$ creates a contextual rank sequence of length $s-2$
using either $3$ or $0$ as the initial color, and
then appends one other 
term at the end of the sequence, either $f_0$
or $\varepsilon(f)$.  These keys are then used
to order the facets of $B_s^{(1)}$ and $B_s^{(2)}$ respectively.

In particular, the contextual component $D(\cdot;q)$ is compared first, and the final entry ($f_0$ for $K_s^{(1)}$ and $\varepsilon(f)$ for $K_s^{(2)}$) breaks ties.
Hence, the $U_a$, $V_a$ families in $B_s^{(2)}$ occur in the order 
$$
U_0,\quad U_1,\quad V_0,\quad V_1.
$$
\begin{example}
For $102, 012 \in B_3^{(1)}$, we have
\begin{align*}
    K_3^{(1)}(102) &= (D(r_1(2);3),1) = (D(1;3),1) = (1,1)\\
    K_3^{(1)}(012) &= (D(r_0(2);3),0) = (D(2;3),0) = (2,0).
\end{align*}
Since $(1,1) \lex (2,0)$, 
$102$ precedes $012$.
For $0121,1012 \in B_4^{(1)}$, we have
\begin{align*}
    K_4^{(1)}(0121) &= (D(r_0(12);3),0) = (D(12;3),0) = (1,0,0)\\
    K_4^{(1)}(1012) &= (D(r_1(21);3),1) = (D(12;3),1) = (1,0,1)
\end{align*}
so $0121$ precedes $1012$ as $(1,0,0) \lex (1,0,1)$ 
The facets of $B_3^{(1)}$ and $B_4^{(1)}$ displayed before are already lexicographically ordered using the respective keys.
\end{example}

\begin{example}
    Consider $s = 4$ with $0231 \in U_0$, $1312 \in U_1$, $0321 \in V_0$, and $1202 \in V_1$; hence these are facets of $B_4^{(2)}$.
    Applying $K_4^{(2)}$ yields
    \begin{align*}
        K_4^{(2)}(0231) &= (D(\rho_{0}(23);0),\varepsilon(0231)) = (D(20;0),0) = (0,0,0)\\
        K_4^{(2)}(1312) &= (D(\rho_{1}(31);0),\varepsilon(1312)) = (D(30;0),0) = (1,0,0)\\
        K_4^{(2)}(0321) &= (D(\rho_{0}(32);0),\varepsilon(0321)) = (D(02;0),0) = (2,0,0)\\
        K_4^{(2)}(1202) &= (D(\rho_{1}(20);0),\varepsilon(1202)) = (D(12;0),0) = (3,0,0).
    \end{align*}
    Observe that the first entry of the contextual rank sequence depends only on the first two colors of the facet.
    More generally, for any $s\geq 3$, this entry is $0$, $1$, $2$, or $3$ according to whether the facet belongs to $U_0$, $U_1$, $V_0$, or $V_1$, respectively.
    For $0232,0201 \in U_0 \subset B_4^{(2)}$, we have
    \begin{align*}
        K_4^{(2)}(0232) &= (D(\rho_{0}(23);0),\varepsilon(0232)) = (D(20;0),1) = (0,0,1)\\
        K_4^{(2)}(0201) &= (D(\rho_{0}(20);0),\varepsilon(0201)) = (D(21;0),0) = (0,1,0).
    \end{align*}
\end{example}

\begin{figure}[h]
\centering
\begin{tikzpicture}[x=0.52cm,y=1cm,font=\footnotesize]
  \foreach \y/\lab/\first/\last/\tie in {%
    3/{$B^{(0)}$}/0/7/8, 2/{$B^{(1)}$}/2/8/0, 1/{$B^{(2)}$}/1/7/0}{%
    \foreach \i in {0,...,8} \draw (\i,\y) rectangle ++(1,0.5);
    \foreach \i in {\first,...,\last} \fill[blue!12] (\i,\y) rectangle ++(1,0.5);
    \foreach \i in {0,...,8} \draw (\i,\y) rectangle ++(1,0.5);
    \node[left] at (-0.25,\y+0.25) {\lab};
  }
  \fill[orange!25] (8,3) rectangle ++(1,0.5);   
  \fill[orange!25] (0,2) rectangle ++(1,0.5);   
  \fill[orange!25] (8,1) rectangle ++(1,0.5);   
  \draw[->,thick,blue!60] (0.15,2.75) -- (7.35,2.75);
  \draw[->,thick,blue!60] (8.35,1.75) -- (2.15,1.75);
  \draw[->,thick,blue!60] (1.15,0.75) -- (7.35,0.75);
  \node[right,blue!60] at (9.2,2.75) {$D(f_0\cdots f_{\ell-1};0)$};
  \node[right,blue!60] at (9.2,1.75) {$D(r_{a}(f_\ell\cdots f_2);3)$};
  \node[right,blue!60] at (9.2,0.75) {$D(\rho_{a}(f_1\cdots f_{\ell-1});0)$};
  \foreach \i in {0,...,8} \node[below] at (\i+0.5,4.1) {\scriptsize $f_{\i}$};
\end{tikzpicture}
\caption{Which part of the word each block key reads (shaded blue, with the direction of reading).
The orange cells are the tie-breakers: $\tau(f_\ell)=f_\ell+1$ in $B^{(0)}$, $f_0$ in
$B^{(1)}$,  $\varepsilon$ in $B^{(2)}$.}
\label{fig:blocks}
\end{figure}
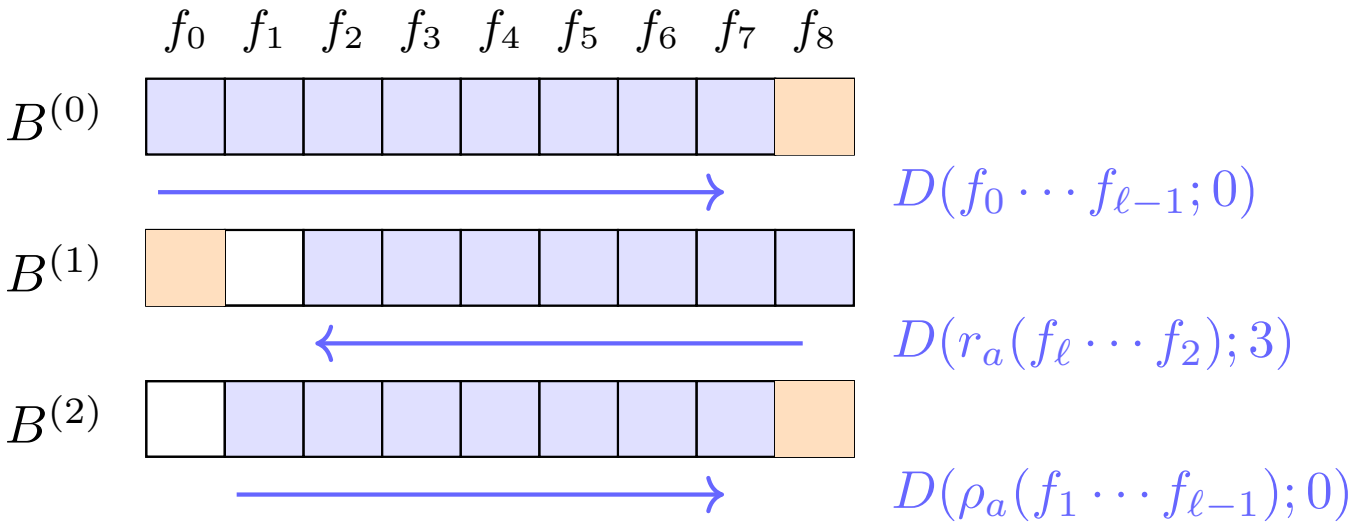

Figure~\ref{fig:blocks} shows the three keys at a glance. 

\begin{lemma}\label{lem: keys are injective}
    For $s \ge 3$ and $i \in \set{0,1,2}$, the key $K_s^{(i)}$ is injective on $B_s^{(i)}$ and hence defines a total order on that block.
\end{lemma}

\begin{proof}
For $B_s^{(0)}$, the injectivity of $D(\,\cdot\,;0)$ recovers
$f_0\cdots f_{s-2}$, and the bijection $\tau$ recovers $f_{s-1}$.
For $B_s^{(1)}$, the final key entry recovers $a=f_0$.
It also determines $f_1=1-a$. With $a$ known, injectivity of
$D(\,\cdot\,;3)$ and of $r_a$ recovers the reversed tail $f_{s-1}\cdots f_2$, and hence the entire facet.
For $B_s^{(2)}$, the first contextual rank $0,1,2,3$ determines
$$
(f_0,f_1) = (0,2),\ (1,3),\ (0,3),\ (1,2),
$$
respectively.
The remaining ranks recover the middle word, and $\varepsilon$ recovers the last color.
\end{proof}

Finally, we construct the facets outside of $B_s^{(0)},B_s^{(1)},$ and $B_s^{(2)}$ recursively using the facets of $\calF_{s-2}$.
Start the recursive construction with
$$
\calS_1=(2,3,0,1),\qquad \calS_2=(23,20,30,31,13,01,02,12).
$$
One can check that these are shelling orders for $\ind(G_1)$ and $\ind(G_2)$.
For $s \ge 3$ and $g \in \calF_{s-2}$, let $L(g)$ be the ordered list specified by Table~\ref{tab: lift table}.
\begin{table}[ht]
    \centering
    \renewcommand{\arraystretch}{1.15}
    \begin{tabular}{@{}cl@{}}
    \toprule
    $(g_0,g_{s-3})$&$L(g)$, in the order to be appended\\
    \midrule
    $(2,2)$&$(03g)$\\
    $(3,1)$&$(12g)$\\
    $(0,1)$&$(12g,13g,03g)$\\
    $(1,2)$&$(03g,02g,12g)$\\
    $(0,2)$&$(03g)$\\
    $(1,1)$&$(12g)$\\
    Other endpoints&$()$, empty list\\
    \bottomrule
    \end{tabular}
    \caption{The lift table from $\calF_{s-2}$ to $\calF_s$ for $s \ge 3$}
    \label{tab: lift table}
\end{table}
Here, for example, $03g$ denotes the concatenation of the two-letter prefix $03$ with the word $g$.
Let $B_s^{(3)}$ be the set of words appearing in the lists $L(g)$ for $g \in \mathcal{F}_{s-2}$. 
To order $B_s^{(3)}$, traverse the facets $g \in \mathcal{F}_{s-2}$ in $\mathcal{S}_{s-2}$ order and append the entries of $L(g)$ in the order shown in Table \ref{tab: lift table}.

For example, we have
$$
B_3^{(3)} = (\textbf{03}2,\textbf{12}1), \qquad B_4^{(3)} = (\textbf{12}31,\textbf{12}01,\textbf{13}01,\textbf{03}01,\textbf{03}02,\textbf{03}12,\textbf{02}12,\textbf{12}12),
$$
where the bolded numbers are the appended two-letter prefix.
Thus the rows of Table~\ref{tab: lift table} are not consecutive facets in the block.
Note that the facets $g \in \calF_{s-2}$ that we are lifting to $B_s^{(3)} \subset \calF_{s}$ must satisfy $g_{s-3} \in \set{1,2}$; the last entry of $g$ must be in $\set{1,2}$.

Whenever a block occurs in a concatenation $\Vert$, it denotes its elements listed in the prescribed order. 
Define
$$
\calS_s=
B_s^{(0)}\cat B_s^{(1)}\cat B_s^{(2)}\cat B_s^{(3)}
~~\mbox{for all $s \geq 3$.}
$$
Write $u <_{\calS_s} f$ when $u$ precedes $f$.
We claim that $\calS_s$ consists of all 
the facets of the simplicial complex $\ind(G_s)$ (see Lemma~\ref{lem: B_s0123 partition F_s}), and moreover,
with respect to this order, $\ind(G_s)$ is shellable.
Because the proof is technical, we have elected 
to defer all the details until  Appendix \ref{AppendixA}.

\begin{theorem}\label{thm: Ind(G_s) is shellable}
The order $\calS_s$ is a shelling of $\ind(G_s)$ for every $s\ge1$.
\end{theorem}

By combining Theorem \ref{thm: Ind(G_s) is shellable} and Corollary 
    \ref{notVD}, we can now prove
Vander Meulen and Van Tuyl's Conjecture \ref{conjecture}:

\begin{corollary}\label{cor: proofofconjecture}
    For every integer $s \geq 4$, the simplicial complex 
    $\ind(G_s)$ is shellable but not vertex decomposable.
\end{corollary}


\section{On the numbers of shellable and vertex decomposable 
independence complexes}\label{sec:partition}

In this section we leverage the fact that ${\rm Ind}(G_s)$
is shellable but not vertex decomposable for all $s \geq 4$
to compare the total number of shellable independence complexes
versus the number of vertex decomposable 
independence complexes.

More precisely, let 
\begin{eqnarray*}
    {\rm sh}(n) & = & |\{G ~|~ \mbox{$G$ is a connected graph on 
    $n$ vertices and ${\rm Ind}(G)$ shellable}\}|~~\mbox{and} \\
    {\rm vd}(n) & = & |\{G ~|~ \mbox{$G$ is a connected graph on 
    $n$ vertices and ${\rm Ind}(G)$ vertex decomposable}\}|.
\end{eqnarray*}
Since  a vertex decomposable simplicial complex is also shellable,
we always have ${\rm sh}(n) \geq {\rm vd}(n)$.  It was shown by
Baker--Vander Meulen--Van Tuyl \cite{BVMVT2018} that ${\rm sh}(n) = {\rm vd}(n)$ for
$n=2,\ldots,10$, but more recently, Van Tuyl 
\cite{VT2026} 
showed that ${\rm sh}(11) > {\rm vd}(11)$, and in fact, ${\rm sh}(11) = {\rm vd}(11)+6$.   
We use the family of circulant graphs $G_s$ 
to show that for $n \gg 0$, we have
${\rm sh}(n) - {\rm vd}(n) \geq p(4\lfloor \frac{n}{8}\rfloor)$, where $p(x)$ is the number of partitions
of $x$, and consequently, 
the difference ${\rm sh}(n) - {\rm vd}(n)$
is superpolynomial.

\begin{figure}[htbp]
    \centering
    \begin{subfigure}{0.32\textwidth}
        \centering
        \includegraphics[width=\linewidth]{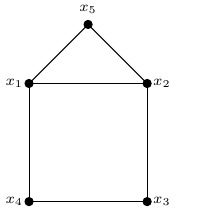}
    \end{subfigure}
    \qquad
    \qquad
    \begin{subfigure}{0.4\textwidth}
        \centering
        \includegraphics[width=\linewidth]{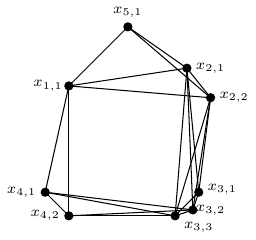}
    \end{subfigure}
    \caption{$G$ and $G^{\bf t}$ with ${\bf t} = (1,2,3,2,1)$}
    \label{fig:cliqueexpansion}
\end{figure}

We require the notion of a  clique expansion of a graph.
Let $G$ be a graph on $n$ vertices $\{x_1,\ldots,x_n\}$ and let 
${\bf t} = (t_1,\ldots,t_n) \in \mathbb{N}^n_{>0}$ be an $n$-tuple
of positive integers.  The {\it ${\bf t}$-expansion of $G$}, denoted
$G^{\bf t}$, is the graph on the vertex set
$$V(G^{\bf t}) = \{x_{i,1},\ldots,x_{i,t_i} ~|~ 1 \leq i \leq n\}$$
and edge set 
$$E(G^{\bf t}) = \{\{ x_{i,j},x_{k,l}\} ~|~ i=k ~\mbox{and}~ j \neq l, ~~\mbox{or}~~
\{x_i,x_k\} \in E(G)\}.$$ 
In other words, the vertex $x_i$ of $G$ is replaced
by a clique of size $t_i$, and if $\{x_i,x_k\}$ 
is an
edge in $G$, we join all vertices in the clique replacing $x_i$
with all the vertices in the clique replacing $x_k$.  
As an example, see Figure~\ref{fig:cliqueexpansion}.

The clique expansion preserves
shellability and vertex decomposability.

\begin{theorem} \label{thm:shellable_vd_expansion}
Let $G$ be a graph on $n$ vertices
and ${\bf t} \in \mathbb{N}^n_{>0}$. Then, 
\begin{enumerate}
    \item \emph{\cite[Theorem 2.7]{MKA2016}} ${\rm Ind}(G)$ is vertex decomposable if and only if
    ${\rm Ind}(G^{\bf t})$ is vertex decomposable.
    \item \emph{\cite[Theorem 2.12]{MKA2016}} if ${\rm Ind}(G)$ is shellable, then ${\rm Ind}(G^{\bf t})$ is shellable. 
\end{enumerate}
\end{theorem}

For a fixed graph $G$ on $n$ vertices and  two vectors ${\bf t},{\bf r} 
\in \mathbb{N}^{n}_{> 0}$, the clique expansions 
$G^{\bf t}$ and $G^{\bf r}$ may be
isomorphic.  As a simple example of this 
phenomenon,
suppose 
$G = K_3$ and ${\bf t} = (1,2,3)$ and ${\bf r} = (2,2,2)$.
Then $G^{\bf t} \cong G^{\bf r} \cong K_6$.    

By making an
additional assumption on $G$, we can show that if $G^{\bf t} \cong G^{\bf r}$,
then there is a relation between ${\bf t}$ and ${\bf r}$.  We
define vertices $x,y$ of a graph $G$ to be {\it true twins} if
$N[x] = N[y]$, that is, the closed neighborhood of both vertices are the
same.  In a complete graph, all pairs of vertices are true twins.  
Although we do not require this, $x,y$ are {\it false twins}
if $N(x) = N(y)$, i.e., the open neighborhoods are the same,
but $\{x,y\}$ is not an edge of $G$.

\begin{lemma}\label{lem:permutation}
    Suppose that $G$ is a graph on $n$ vertices with no true twins.
    If $G^{\bf t} \cong G^{\bf r}$ for some ${\bf t}, {\bf r} \in \mathbb{N}^n_{>0}$, then there is a permutation $\sigma \in S_n$ such that
    $$(r_1,\ldots,r_n) = (t_{\sigma(1)},t_{\sigma(2)},\ldots,t_{\sigma(n)}),$$
    i.e., ${\bf t}$ and ${\bf r}$ contain the same entries, but possibly in
    a different order.
\end{lemma}

\begin{proof}
    We start by proving the claim that two vertices $x_{i,a}$ and $x_{j,b}$  
    in $G^{\bf t}$  are true twins if and only if $i=j$.

    Indeed, if $i=j$, then 
    it follows from the construction of $G^{\bf t}$ that $N[x_{i,a}]= 
    N[x_{i,b}]$.   For the other direction, we now suppose that $i \neq j$. 
    If $x_{i,a}$ and $x_{j,b}$ are true twins, then $\{x_{i,a},x_{j,b}\}$
    is an edge of $G^{\bf t}$, and thus $\{x_i,x_j\}$ is an edge of 
    $G$.  Let $x_k$ be any other neighbor of $x_i$ in $G$.  Then
    $x_{k,1}$ is a neighbor of $x_{i,a}$ in $G^{\bf t}$, and thus
    $x_{k,1}$ is a neighbor of $x_{j,b}$ since we are assuming that 
    $x_{i,a}$ and $x_{j,b}$ are true twins.  But this then means that 
    $x_k$ is also a neighbor of $x_j$.  Hence, we have 
    $N[x_i] \subseteq N[x_j]$.  A similar argument shows that
    $N[x_j] \subseteq N[x_i]$. Thus $x_i$ and $x_j$ are true twins in $G$,
    contradicting the fact that $G$ has no true twins.  So our claim holds.

    Now suppose $G^{\bf t} \cong G^{\bf r}$ for some ${\bf t}, {\bf r} \in \mathbb{N}^n_{>0}$.  Since a graph isomorphism takes an edge to an
    edge, it must take a true twin to another true twin.  So, all
    the vertices of $\{x_{i,1},\ldots,x_{i,t_i}\}$ in $G^{\bf t}$ that
    are pairwise twins and form a clique of size $t_i$ must be mapped
    to a clique of equal size in $G^{\bf r}$ of the form 
    $\{x_{j,1},\ldots,x_{j,r_j}\}$ for some $r_j$ that appears
    in ${\bf r}$, and since the cliques must have equal size, this
    gives $t_i = r_j$.  Because this is true for each $i \in \{1,\ldots,n\}$,
    we have that the entries of  ${\bf t}$ and ${\bf r}$ are the
    same up to permutation of their order.
\end{proof}

Since we wish to apply this result to $G_s$ for all $s \geq 4$, we verify
that $G_s$ has no true twins.

\begin{lemma}\label{lem:truetwins}
The graph $G_s = C_{4s}(1,s,2s)$ with $s \geq 4$ 
has no true twins.
    \end{lemma}

\begin{proof}
    The graph $G_s$ is vertex transitive. Thus, it is enough to show that 
    the vertex $0 \in \{0,1,\ldots,4s-1\}$ has no true twin.  By construction,
    $N[0] = \{0,1,s,2s,3s,4s-1\}$.  If $0$ was part of a true twin, its
    twin would have to be one of these vertices.
    But $2 \in N[1], s+1 \in N[s],
    2s+1 \in N[2s]$, $3s+1 \in N[3s]$ and $4s-2 \in N[4s-1]$.  So
    $N[0] \neq N[i]$ for any $i \in \{1,s,2s,3s,4s-1\}$. We use
    the fact that $s \geq 4$ to justify why $3s+1 \neq 4s-1$
    and $4s-2 \neq 3s$. Thus,
    $G_s$ has no true twin. 
\end{proof}

Recall that for a positive integer $n$, a {\it partition} of 
$n$ is a tuple $\boldsymbol{\lambda} = 
(\lambda_1,\ldots,\lambda_t)$ with $\sum_{i=1}^t \lambda_i = n$
and $\lambda_1 \geq \lambda_2 \geq  \cdots \geq  \lambda_t \geq 1$.  We let
$p(n)$ denote the number of distinct partitions of $n$.   As
an example, $p(5) =7$ since the distinct partitions of $5$ are
$$(1,1,1,1,1),~~(2,1,1,1),~~~(2,2,1),~~~(3,1,1),~~~(3,2),~~~(4,1),~~~(5).$$
With this
notation, we come to the main result of this section.
\begin{theorem}\label{thm:compare_sh_vd}
    Suppose that $n \geq 32$, and $s = \lfloor \frac{n}{8} \rfloor$. Then
    $${\rm sh}(n) - {\rm vd}(n) \geq p(4s).$$
\end{theorem}

\begin{proof}
    Using the division algorithm, we can write $n=8s+ r$ with $0 \leq r < 8$.   
    
    Let $\boldsymbol{\lambda}_1,\ldots,
    \boldsymbol{\lambda}_{p(4s)}$ be the $p(4s)$ partitions of 
    the integer $4s$.   Every partition has at most $4s$ entries.  
    For each $\boldsymbol{\lambda}_i$, we create a $4s$-tuple ${\bf r}_i$ 
    by ``padding'' $\boldsymbol{\lambda}_i$ with zeroes to get the
    correct length.  Then, for $i=1,\ldots,p(4s)$, set 
    ${\bf t}_i = {\bf r}_i + (1+r,1,\ldots,1)$ where the second vector has
    length $4s$ and the $r$ is the remainder
    from the expression $n = 8s+r$.   By 
    construction, the entries in each vector
    ${\bf t}_i$ sum to $n= 8s+r$.

    Let $G_s = C_{4s}(1,s,2s)$, and 
    form the $p(4s)$ clique expansions
    $G_s^{{\bf t}_1},\ldots,G_s^{{\bf t}_{p(4s)}}$.  Since $G_s$ is connected,
    all of these graphs are connected. 
    By construction,
    the entries of each tuple ${\bf t}_i \in \mathbb{N}^{4s}_{>0}$ sum to $8s+r$,
    so each expansion is a graph on $n = 8s+r$ vertices.  We claim that
    all of these graphs are pairwise non-isomorphic.  Indeed, since the
    graph $G_s$ has no true twins by Lemma \ref{lem:truetwins}, if
    $G_s^{{\bf t}_i} \cong G_s^{{\bf t}_j}$, then by
    Lemma \ref{lem:permutation} ${\bf t}_i$ is a 
    permutation of the elements of ${\bf t}_j$.   
    Since $\boldsymbol\lambda_i$ is weakly decreasing and the extra $r$ is added to its largest entry, $\mathbf t_i$ is weakly decreasing, and likewise $\mathbf t_j$. Two weakly decreasing vectors that are permutations of each other are equal, so $\mathbf t_i=\mathbf t_j$, hence $\mathbf r_i=\mathbf r_j$ and $\boldsymbol\lambda_i=\boldsymbol\lambda_j$.
       Consequently, all $p(4s)$
    clique expansions are pairwise non-isomorphic.

    Since $s \geq \frac{32}{8} =4$, the 
    complex 
    ${\rm Ind}(G_s)$ is shellable but not vertex decomposable by 
    Corollary \ref{cor: proofofconjecture}.
    By Theorem~\ref{thm:shellable_vd_expansion}, 
    the $p(4s)$ 
    independence complexes of $G_s^{{\bf t}_1},\ldots,G_s^{{\bf t}_{p(4s)}}$
    on $8s+r$ vertices are all shellable but not vertex decomposable.  
    Hence ${\rm sh}(n) - {\rm vd}(n) \geq p(4s)$.
\end{proof}

\begin{remark}
    In the previous proof, we only used the graph $G_s = C_{4s}(1,s,2s)$
    of $s = \lfloor \frac{n}{8} \rfloor$ to build $p(4s)$ graphs
    on $n$ vertices whose independence
    complexes are shellable but not vertex decomposable.
    This lower bound is far from optimal.   For example, we could build clique
    expansions of all the graphs $G_4,G_5,\ldots,G_s$ to construct
    graphs on $8s+r$ vertices whose independence complexes
    are shellable but not vertex decomposable.
    However, one would then need to show that none of the expansions
    of $G_{s_a}$ and $G_{s_b}$ are isomorphic.  Since our
    goal is to understand the eventual growth of ${\rm sh}(n)-{\rm vd}(n)$, 
    which is formalized below, we leave improvements of this bound 
    for future work.
\end{remark}

A function $f(n)$ is said to be {\it superpolynomial} if it grows
faster than $n^c$ for any real number $c$.   
By the previous result, the function $f(n) = 
{\rm sh}(n) - {\rm vd}(n)$,
the difference between the number of connected
graphs on $n$ vertices with shellable independence complexes and those
that are vertex decomposable, 
is superpolynomial.  This result is simply 
a consequence of the celebrated
asymptotic formula for $p(n)$ of Hardy and Ramanujan
\cite{HardyRamanujan}, but applied
to $p(4s)$.

\begin{corollary}
    With the notation as above,
    $${\rm sh}(n) - {\rm vd}(n) \geq 
    p\left(4\left\lfloor \frac{n}{8} \right\rfloor\right) \sim
    \frac{1}{16\lfloor\frac{n}{8}\rfloor\sqrt{3}} {\rm exp}
    \left(\pi\sqrt{\frac{8}{3}\left\lfloor \frac{n}{8} \right\rfloor}\right).$$
    In particular, ${\rm sh}(n) - {\rm vd}(n)$ is a 
    superpolynomial function.
\end{corollary}


\appendix
\section{Proof of Theorem~\ref{thm: Ind(G_s) is shellable}}\label{AppendixA}

In this appendix, we work out all the details for the proof
Theorem \ref{thm: Ind(G_s) is shellable}.  Recall that
given any two facets $F,G \in {\rm Ind}(G_s)$ with $G <_{\mathcal{S}_s }F$, we need to find another facet $F'$ with 
$F' <_{\mathcal{S}_s} F$ and $|F' \cap F| = |F|-1$.  Our proof
then breaks into a number of cases depending upon which 
of the four sets $B_s^{(0)}, B_s^{(1)}, B_s^{(2)}, B_s^{(3)}$ 
the facets $G$ and $F$ belong to.

\subsection{Local shelling lemmas}
We first prove some lemmas we use throughout this section.
For a facet $f = f_0\cdots f_{s-1} \in \calF_s$ and a set $Q \subseteq \calF_s$, let
$$
    E_Q(f) = \Set{i \in [s-1]_0}{\text{ there exists } f' \in Q \text{ where $f'$ differs from $f$ only at position $i$}}.
$$
When $Q$ consists of preceding facets, such an $f'$ is an \emph{earlier ridge witness} (of $f$) at position $i$.
For a set of positions $I$, we write $f|_I = \Set{(i,f_i)}{i \in I}$.
The usual shelling criterion takes the following coordinate form.

\begin{lemma}\label{lem: ridge criterion}
    An order $\prec$ on $\calF_s$ is a shelling order if and only if for every pair $u \prec f$, there exists $f' \prec f$ and a coordinate $i$ such that 
    $$
    u_i \neq f_i, \qquad f'\neq f, \qquad f_j' = f_j \text{ for all } j \neq i. 
    $$
    In particular, it suffices to choose, for each $f$, a set of coordinates $I_f$ such that every $i \in I_f$ has an earlier ridge witness and every earlier facet $u$ differs from $f$ at some coordinate in $I_f$.
\end{lemma}


In a shelling, $f|_{E_Q(f)}$ is the unique minimal new face contained in $f$, also called the \textit{restriction face} of $f$ under the given shelling order \cite{stanley_cca_book}.

The next two lemmas provide local constructions of earlier ridge witnesses and will be used throughout this section. 
In the statements below, we use the contextual lexicographical
order $\prec_{c,L}$ as defined in Section \ref{subsec: ind comp of K_4 times P_s}.

\begin{lemma}[Local repair]\label{lem: local repair}
    Let $m \ge 1$, $L \in \ZZ_4$, and let $u = u_0\cdots u_m$ and $f = f_0 \cdots f_m$ proper words of length m+1 
    (consecutive colors distinct)
    of $\mathcal{F}_s$ with $u_0,f_0 \neq L$.
    Suppose that
    $$
    u_0\cdots u_{m-1} \prec_{c,L} f_0 \cdots f_{m-1}
    $$
    and let $i < m$ be their first differing position.
    No equality between $u_m$ and $f_m$ is assumed.
    Unless $i = m-1$ and $(u_i,f_i,f_m) \in \set{(0,1,0),(2,3,2)}$,
    there is a proper word $f' = f'_0 \cdots f'_m$ satisfying
    $$
    f'_0 \neq L, \qquad f'_m = f_m,\qquad f'_0\cdots f'_{m-1} \prec_{c,L} f_0\cdots f_{m-1},
    $$
    and differing from $f$ at exactly one coordinate $k \in \set{i,i+1} \cap [m-1]_0$ with $u_k \neq f_k$.
    Moreover, if $f_0 \in O(L)$, then $f'_0 \in O(L)$.
    Finally, in the exceptional cases $i = m-1$ with $(u_i,f_i,f_m) \in \set{(0,1,0),(2,3,2)}$, we have $u_m \neq f_m$.
\end{lemma}

\begin{proof}
    Set $u_{-1} = f_{-1} = L$ and $p = u_{i-1} = f_{i-1}$.
    The color $u_i$ precedes $f_i$ in the preference order determined by $p$.
    Change only the indicated coordinate of $f$ to obtain $f'$:
    $$
    \begin{tabular}{c|c|c}
     Condition  & Coordinate & New color \\
     \hline
     $u_i \neq f_{i+1}$    & $i$  & $u_i$\\
    $u_i = f_{i+1}$, $f_i \not\in O(p)$  & $i$  & $t \in O(p)\setminus \set{f_{i+1}}$\\
    $u_i = f_{i+1}$, $f_i \in O(p)$, $i < m-1$    & $i+1$  & $t \in O(f_i)\setminus \set{f_{i+2}}$
    \end{tabular}
    $$
    The $f'$ from the first two rows are proper words with smaller contextual keys than $f$ with $u_i \neq f_i$.
    In the third row, we must have $(u_i, f_i) \in \set{(0,1),(2,3)}$ since $u_0\cdots u_{m-1} \prec_{c,L} f_0\cdots f_{m-1}$.
    Thus $f_{i+1} = u_i$ and $f_i$ are in the same (high/low) pair, so changing $f_{i+1}$ into an element in $O(f_{i})$ decreases its rank.
    Properness gives $u_{i+1} \neq u_i = f_{i+1}$.
    All three constructions in the table preserve $f_m$.
    When $f_0 \in O(L)$, either position 0 of $f$ is unchanged when $i > 0$, or when $i = 0$, the first row of the table replaces $f_0$ with $u_0$ which must be in $O(L)$ as the rank of $u_0$ must be smaller than the rank of $f_0$.

    The only case not covered by this table is when $i = m-1$, $u_i = f_{i+1}$, and $f_i \in O(p)$.
    These conditions imply that $(u_{m-1},f_{m-1},f_m) \in \set{(0,1,0),(2,3,2)}$.
    Properness of $u$ yields $u_{m} \neq u_{m-1} = f_m$.
\end{proof}

\begin{lemma}[Fixed boundary colors]\label{lem: path coloring}
    Let $m \geq 1$, and fix $L,R \in \ZZ_4$.
    Define the set of all four-colorings of a path with fixed end point colors $L$ and $R$ to be
    $$
    P_m(L,R) = \Set{x = x_0\cdots x_{m-1}}{x_0 \neq L,\ x_{m-1} \neq R, \text{ and } x_i \neq x_{i+1} \text{ for all } 0 \le i < m-1}.
        $$
    Suppose $f,u \in P_m(L,R)$ satisfy $u \prec_{c,L} f$, and let $i$ be the smallest index where $f_i \neq u_i$.
    Then, there exists $f' \in P_m(L,R)$ with $f' \prec_{c,L} f$ differing from $f$ at exactly one position $k\in \set{i,i+1} \cap [m-1]_0$ for which $f_k \neq u_k$.
    If $f_0,u_0 \in O(L)$, then $f'$ can be chosen with $f'_0 \in O(L)$.
\end{lemma}

\begin{proof}
 Apply Lemma~\ref{lem: local repair} after appending $R$ to both words $u$ and $f$; set $u_m = f_m = R$.
 The exceptional cases are impossible since $u_m = f_m$.
 Deleting $R$ from the $f'$ obtained from Lemma~\ref{lem: local repair} proves the claim.
\end{proof}

In the remaining proofs in the section, the unmentioned coordinates remain unchanged.

\subsection{Shellability of the three initial blocks}\label{subsec: three blocks}

In this subsection, we prove that the total order $<_{\calS_s}$ is a shelling of $\gen{B_s^{(0)} \cup B_s^{(1)}\cup B_s^{(2)}}$.

For the next four lemmas, assume $s \geq 4$ and $\ell = s -1$.

\begin{lemma}\label{lem: B_s0 is shellable}
    The restriction of $\calS_s$ to $B_s^{(0)}$ is a shelling.
\end{lemma}

\begin{proof}
    Let $f = f_0\cdots f_{\ell} \in B_s^{(0)}$ and $u = u_0\cdots u_{\ell} \in B_s^{(0)}$ with $u <_{\calS_s} f$.
    Let $i$ be the smallest coordinate where $f$ and $u$ differ (just like in Lemmas  \ref{lem: local repair} and ~\ref{lem: path coloring}).
    Our goal is to construct $f' \in B_s^{(0)}$ with $f' <_{\calS_s} f$ by changing a single coordinate of $f$ where $u$ and $f$ differ.

    Suppose first that $f_0$ is low and $i>0$. Then $u_0=f_0$.
    Since both facets lie in $B_s^{(0)}$, their last colors also agree:
$$
    u_\ell=f_\ell=d_{f_0}.
$$
    Their interior words $f_1 \cdots f_{s-2}$ and $u_1 \cdots u_{s-2}$ therefore have the same boundary colors.
    By the definition of $K_s^{(0)}$, the inequality $u<_{S_s}f$ gives the contextual comparison required by Lemma~\ref{lem: path coloring}, which provides the desired earlier ridge witness.

    Now suppose that $f_0$ is low and $i = 0$; hence $f_0 \neq u_0$.
    Replace $f_0$ by a high color avoiding $f_1$; this satisfies the closing condition as $f_\ell \in \set{0,3}$ and is earlier by the initial preference of $K_s^{(0)}$.

    Now suppose that $f_0$ is high.
    If $i = 0$, then $(u_0,f_0) = (2,3)$ as $u <_{\calS_s} f$.
    Use the following table to replace the indicated coordinate of $f$ with the new color to obtain $f'$:
    $$
    \begin{tabular}{c|c|c}
        Condition & Coordinate & New Color \\
        \hline
        $f_1 \neq 2, f_\ell \neq 1$  & 0 & 2\\ 
        $f_1 \neq 2, f_\ell = 1$  & $\ell$ & $t \in \set{3,0} \setminus \set{f_{\ell -1}}$\\ 
        $f_1 = 2$  & 1 & $t \in \set{0,1} \setminus \set{f_{2}}$\\ 
    \end{tabular}
    $$
    The $f'$ obtained this way are all valid facets earlier than $f$.
    In the last two rows, we have $u_\ell \neq 1$ and $u_1 \neq 2$, respectively, so the changed coordinate is a disagreement between $u$ and $f$ as desired.

    On the other hand, if $f_0$ is high and if $i = \ell$, then use $f' = u$.
    For $1 \leq i < \ell$, apply Lemma~\ref{lem: local repair} to the words $u$ and $f$ with $m = \ell$ and $L = 0$.
    Here, $u_0 = f_0$ is high, and the required prefix inequality follows from $u <_{\calS_s} f$.
    The non-exceptional conclusion changes an interior coordinate and decreases the contextual key.
    Both end points of $f'$ agree with those of $f$, so $f'$ satisfies the closing condition and $f' \in B_s^{(0)}$.

    The exceptional cases are precisely
    $$
    i = \ell-1,\qquad (u_i,f_i,f_\ell) = (0,1,0) \text{ or } (2,3,2).
    $$
    In these cases, replace $f_\ell$ by 3 or 0, respectively.
    The $f'$ obtained these ways are facets of $B_s^{(0)}$ and are earlier as $\tau(f'_\ell) < \tau(f_\ell)$ in $K_s^{(0)}$.
    Also, Lemma~\ref{lem: local repair} gives $u_\ell \neq f_\ell$ as desired.
\end{proof}

\begin{lemma}\label{lem: B0 u B1 is shellable}
    The restriction of $\calS_s$ to $B_s^{(0)} \cup B_s^{(1)}$ is a shelling.
\end{lemma}

\begin{proof}
    By Lemma~\ref{lem: B_s0 is shellable}, it suffices to consider $u <_{\calS_s} f$ with $f \in B_s^{(1)}$.
    We construct a ridge witness of $f$ at an index $i$ where $u_i \neq f_i$.
    Write $a = f_0$, $f_1 = \bar{a}$, and $z = f_\ell$.
    If $u_0 \neq a$ (so $i = 0$), replace $f_0$ by a high color avoiding $z+1$.
    This gives a ridge witness in $B_s^{(0)}$.
    So assume that $u_0 = a$ ($i > 0$).

    First suppose that $u \in B_s^{(0)}$.  So if 
    $u_0 = a$, then $u_\ell = 3a$ working modulo 4.
    We set $d_a =3a$.
    Because $u \in B_s^{(0)}$, we have
    $u_\ell = d_a \neq f_\ell$.
    We have three cases to consider.
    For each case, replace the color of $f$ by the new color at the displayed coordinate in the following table:
    $$
    \begin{tabular}{c|c|c}
       Condition  & Coordinate & New color\\
       \hline
        $f_{\ell -1} \neq d_a$ & $\ell$ & $d_a$\\
        $f_{\ell - 1} = d_a$, $z = 2-a$ & $\ell$ & $a+1$\\
        $f_{\ell - 1} = d_a$, $z = a+1$ & $\ell - 1$ & $q \in \ZZ_4$ with $r_a(q) \in \set{2,3}$ and $q \neq f_{\ell - 2}$\\
    \end{tabular}
    $$

In the last row, $u_{\ell-1}\neq u_\ell = d_a=f_{\ell-1}$, so the changed
coordinate is a disagreement between $u$ and $f$.
Since $f_1 = \bar{a} \neq d_a = f_{\ell-1}$, we have $\ell - 1 \geq 2$, so the
replacement does not change $f_0$, $f_1$, or $f_\ell$, and the resulting facet
remains in $B_s^{(1)}$. (Note that $q \neq f_\ell$ since $r_a(f_\ell) = r_a(a+1) = 1$.)
The replacement also decreases the key $K_s^{(1)}$: the first entry is unchanged,
and the second entry is the rank of the transformed color at position $\ell-1$
with respect to the preceding transformed color $r_a(z) = 1$.
The old transformed color $r_a(d_a)=0$ has rank $2$, while the new transformed
color $r_a(q) \in \set{2,3}$ has rank $0$ or $1$.

Now suppose that $u \in B_s^{(1)}$.
Then $u_1 = f_1 = \bar{a} = 1-a$.
The words
$$
U = r_a(u_\ell \cdots u_2), \qquad F = r_a(f_\ell \cdots f_2)
$$
belong to $P_{\ell-1}(3,r_a(\bar{a}))$ with $U \prec_{c,3} F$, using the notation of Lemma~\ref{lem: path coloring}.
Apply Lemma~\ref{lem: path coloring} to obtain an earlier word $F'$, and reconstruct $f'$ by applying $r_a^{-1}$ to $F'$ and reversing the result.
Then, $f'$ has the same prefix as $f$ (as $u_0 = f_0$ and $u_1 = f_1$).
If the first color of $F'$ is 0 (so $r_a(f'_{\ell}) = 0$), then $f' \in B_s^{(0)}$; if it is $1$ or $2$, then $f' \in B_s^{(1)}$ with $f' <_{\calS_s} f$ by the construction of $F'$.
Since $r_a(a-1) = 3$ and $F' \in P_{\ell -1}(3,r_a(\bar{a}))$, we have $f'_\ell \neq a-1$, so $f'$ satisfies the closing condition and is a facet.
\end{proof}

The next two lemmas are used in Lemma~\ref{lem: B_s012 is shellable}.

\begin{lemma}\label{lem:B2-fixed-prefix}
Let $u,f\in B_s^{(2)}$ satisfy $u<_{\calS_s}f$ and
$(u_0,u_1)=(f_0,f_1)$.
Then there is a facet $f'\in B_s^{(0)}\cup B_s^{(2)}$ with
$f'<_{\calS_s}f$ that differs from $f$ at exactly one
coordinate $i$ for which $u_i\ne f_i$.
\end{lemma}

\begin{proof}
    Write $a = f_0 = u_0$, $x_j = \rho_a(f_j)$ and $y_j = \rho_a(u_j)$ for all $j \in [\ell]$.
    Since the pair $(f_0,f_1)$ determines whether a facet of $B_s^{(2)}$ lies in $U_a$ or in $V_a$, the facets $u$ and $f$ lie in the same one of these two sets.
    In particular, the first entries of $K_s^{(2)}(u)$ and $K_s^{(2)}(f)$ agree, so whenever $x_2\cdots x_{\ell-1} \neq y_2 \cdots y_{\ell-1}$, the inequality $u <_{\calS_s} f$ gives $y_2\cdots y_{\ell-1} \prec_{c,x_1} x_2\cdots x_{\ell-1}$.
    If $u,f \in V_a$, then the words $x_2x_3\cdots x_{\ell - 1}$ and $y_2y_3 \cdots y_{\ell -1}$ have fixed boundary colors $x_1 = y_1 = \rho_a(3-a)$ and $x_\ell = y_\ell = \rho_a(a+1)$.
    Then we have $x_2,y_2 \in \set{2,3} = O(x_1)$.
    Thus we can apply Lemma~\ref{lem: path coloring} to obtain a word $w_2\cdots w_{\ell - 1}$ with $w_2 \in O(x_1)$ (hence $\rho_a^{-1}(w_2) \neq a$), and apply $\rho_a^{-1}$ to obtain a ridge witness of $f$ in $V_a$.

    Now suppose that $u,f \in U_a$.
    If $x_2x_3 \cdots x_{\ell - 1} = y_2y_3 \cdots y_{\ell - 1}$, then use $f' = u$.
    Else, apply Lemma~\ref{lem: local repair} on $x_2x_3 \cdots x_{\ell}$ and $y_2y_3 \cdots y_{\ell}$ with $m = \ell - 2$ and $L = x_1 = y_1$.

    In the nonexceptional case, Lemma~\ref{lem: local repair} preserves the last color and produces an earlier middle word under $\prec_{c,L}$.
    If $f_\ell=a+1$, there is no additional restriction on $f_2$.
If $f_\ell=2-a$, then $x_2\in\{0,1\}=O(x_1)$, and the last part of Lemma~\ref{lem: local repair} guarantees that the new color at position $2$ also lies in $O(x_1)$.
       Thus the resulting facet remains in $U_a$.
    
    In the exceptional cases, we have $(y_{\ell - 1}, x_{\ell-1},x_\ell) \in \set{(0,1,0),(2,3,2)}$.
    Thus $x_\ell$ is even, so $f_\ell = 2-a$, and $\rho_a(d_a) \in O(x_{\ell - 1})$.
    Replacing $f_\ell$ by $d_a$ therefore gives a valid facet in $B_s^{(0)}$.
    Lemma~\ref{lem: local repair} gives $x_\ell \neq y_\ell$ as required.
\end{proof}

\begin{lemma}\label{lem: B2 compare B0}
Let $f\in B_s^{(2)}$ with $f_0 = a$.
Suppose that $f_\ell=a+1$ and  $u\in B_s^{(0)}$ has 
$u_0=a$. Then there is a facet
$f'\in B_s^{(0)}\cup B_s^{(2)}$ with $f'<_{\calS_s}f$
that differs from $f$ at exactly one coordinate $i$
for which $u_i\ne f_i$.
\end{lemma}

\begin{proof}
    Since $u \in B_s^{(0)}$ and $u_0 = a$, we get $u_\ell = d_a = 3a$.
    If $f_{\ell - 1} \neq d_a$, replace $f_\ell$ by $d_a$, obtaining a witness in $B_s^{(0)}$.
    Otherwise, $f_{\ell - 1} = d_a = u_\ell \neq u_{\ell - 1}$.
    Write $x_j = \rho_a(f_j)$ and replace $x_{\ell-1}$ by the even color in $O(x_{\ell - 2})$.
    Both $x_{\ell - 1} = \rho_a(d_a)$ and $x_\ell = \rho_a(a+1)$ are odd, so this replacement avoids its neighbors and lowers the rank to zero.
    In the case when $s > 4$, we have $s - 2 > 2$, and hence $f' \in B_s^{(2)}$. 
    When $s = 4$, the changed coordinate of $f$ is exactly 2.
    If $f \in U_a$, then $f' \in U_a$; there is no additional requirement on $f_2'$ when $f_\ell = a+1$.
    If $f \in V_a$, which requires $f_2 \neq a$, then the new value of $x_2$ is $2$, the even color in $O(x_1) = \set{2,3}$, so the new color at coordinate $2$ is $\rho_a^{-1}(2)$, which is $2$ if $a=0$ and $0$ if $a=1$; in either case it differs from $a$, hence $f' \in V_a$.
\end{proof}

\begin{lemma}\label{lem: B_s012 is shellable}
For $s\ge3$, the restriction of $\calS_s$ to $B_s^{(0)}\cup B_s^{(1)}\cup B_s^{(2)}$ is a shelling.
\end{lemma}

\begin{proof}
    For $s=3$, the following choices of $I_f$ satisfy Lemma~\ref{lem: ridge criterion}:
$$
\begin{array}{c|l}
I_f&f\\ \hline
\varnothing&203\\
\set{2}&202,\ 210,\ 301\\
\set{1}&213,\ 230,\ 323\\
\set{1,2}&212,\ 232,\ 320,\ 321,\ 131\\
\set{0}&303,\ 020,\ 123\\
\set{0,1}&313,\ 030,\ 010,\ 103,\ 132\\
\set{0,2}&310,\ 102,\ 012,\ 101,\ 021\\
\set{0,1,2}&031
\end{array}
$$
Note that the facets are still ordered by their block keys, not by the rows of this table.
Indeed, each listed position has an earlier ridge witness, and no earlier facet contains $I_f$.

Assume $s \geq 4$, put $\ell = s - 1$, and let $u <_{\calS_s} f$ be two facets in $B_s^{(0)} \cup B_s^{(1)} \cup B_s^{(2)}$.
By Lemma~\ref{lem: B0 u B1 is shellable}, we assume $f \in B_s^{(2)}$.
Write
$$
a = f_0, \qquad b = f_1, \qquad c = f_2,\qquad z = f_\ell. 
$$
Lemma~\ref{lem:B2-fixed-prefix} handles the case in which $u\in B_s^{(2)}$ and $(u_0,u_1)=(f_0,f_1)$. 
We therefore exclude this case from the analysis below.

\emph{Case 1:} $f \in U_a$ and $z = a+1$.
If $u_0 \neq a$, then replace $f_0$ by $3 - a$, obtaining $f' \in B_s^{(0)}$.
Suppose $u_0 = a$.
If $u \in B_s^{(0)}$, then use Lemma~\ref{lem: B2 compare B0}.
Otherwise, the only remaining possibility is $u \in B_s^{(1)}$, so $u_1 = \bar{a}$.
If $c \neq \bar{a}$, replace $f_1$ by $\bar{a}$.
If $c = \bar{a}$, then $u_2 \neq u_1 = \bar{a} = c$.
So, replace $\rho_a(f_2)$ by a color in $\set{0,1}\setminus \set{\rho_a(f_3)}$ and apply $\rho_a^{-1}$ to obtain $f'$; in this case, $f' \in U_a$ with a lower contextual key rank since $\rho_a(f_1),\rho_a(f_2) \in \set{2,3}$.

\emph{Case 2:} $f \in U_a$ and $z = 2 - a$.
Since $f_2 = c \neq \bar{a}$, replacing $f_1$ by $\bar{a}$ gives an earlier ridge witness $f' \in B_s^{(1)}$.
There is also an earlier ridge witness at $\ell$: replace $f_\ell$ by $q \in \set{d_a, a+1}\setminus \set{f_{\ell-1}}$.
If $q = d_a$, then $f' \in B_s^{(0)}$.
If $q = a+1$, then $f' \in U_a$ with $\varepsilon(f') = 0$ and $\varepsilon(f) = 1$.
We claim that any $u$ preceding $f$ satisfies either $u_1 \neq f_1$ or $u_\ell \neq f_\ell$.
If $u \in B_s^{(0)}$, assume for a contradiction that $u_1 = f_1$ and $u_\ell = f_\ell$.
By properness, we have $u_0 \neq u_1 = a+2$.
By the closing condition, we also get $u_0 \neq u_\ell + 1 = 3 - a$.
Since $\set{a+2,3-a} = \set{2,3}$, $u_0$ must be a low color.
Since $u_\ell = f_\ell = 2 - a \in \set{1,2}$, we have $u \in H_s$, contradicting that $u \in B_s^{(0)}$.
If $u \in B_s^{(1)}$, then $u_1 = 1 - u_0$ which is low, whereas $f_1 = a+2$ is high, so $u_1 \neq f_1$.
If $u \in B_s^{(2)}$, then $u$ is in either $ U_0$ or $U_1$ as $f \in U_a$ with $u<_{\calS_s} f$.
If $u \in U_a$, then $u_0 = f_0$ and $u_1 = f_1$, which is excluded.
Thus the only remaining possibility is $a = 1$ (so $f \in U_1$) with $u \in U_0$, giving $u_1 \neq f_1$.
Thus any $u$ smaller than $f$ satisfy either $u_1 \neq f_1$ or $u_\ell \neq f_\ell$, so one can use the replacement mentioned earlier to obtain $f'$.

\emph{Case 3:} $f \in V_a$.
Then $b = 3 - a$ and $z = a+1$, and $c \neq a$.
If $u_0 \neq a$, then replace $f_0$ by $\bar{a}$ obtaining $f' \in U_{\bar{a}}$.
Suppose $u_0 = a$.
If $u \in B_s^{(0)}$, apply Lemma~\ref{lem: B2 compare B0}.
Otherwise, after excluding the case where $u,f \in V_a$, we get
$u \in B_s^{(1)} \cup U_a$, giving $u_1 \neq f_1$.
Replace $f_1$ by a color in $\set{\bar{a},a+2}\setminus \set{c}$.
Then $f' \in B_s^{(1)}$ or $f' \in U_a$, respectively.
\end{proof}

\subsection{Shellability of \texorpdfstring{$\ind(G_s)$}{Ind(Gs)}}

Now we show that the order $\calS_s$ is a shelling for $\ind(G_s)$.
We begin by showing that the four blocks partition $\calF_s$.

\begin{lemma}\label{lem: B_s0123 partition F_s}
For every $s\ge3$, the four blocks partition $\calF_s$:
$$
\calF_s
=
B_s^{(0)}\mathbin{\sqcup}B_s^{(1)}
\mathbin{\sqcup}B_s^{(2)}\mathbin{\sqcup}B_s^{(3)}.
$$
\end{lemma}

\begin{proof}
The first three blocks are disjoint as described earlier.
Now let $f \in \calF_s$ be a facet not in the first three blocks and write
$$
(f_0,f_1,f_2,f_{s-1}) = (a,b,c,z).
$$
Then $a \in \set{0,1}$, $z \in \set{1,2}$ (as $f \in H_s$), and $b \in \set{2,3}$ (as $b \neq a$, $b \neq \bar{a}$ by $b \not\in B_s^{(1)}$).
Since $f \not\in B_s^{(2)}$, $f$ must satisfy the following:
$$
\begin{tabular}{c|c}
    $z$ & $b$ and $c$ \\
    \hline
 $a + 1$  & $(b,c) = (3-a,a)$\\
 $2 - a$ & $b = 3-a$, or $(b,c) = (a+2,1-a)$\\
\end{tabular}
$$

If $c$ is low, then $c\neq z+1$, since $z+1$ is high.
If $c$ is high, the table forces $z=2-a$ and $b=3-a$.
Properness gives $c\neq b$, and so $c=2+a$.
Hence $(c,z)$ is either $(2,2)$ or $(3,1)$, and again $c\neq z+1$.
Thus the suffix $g=f_2f_3\cdots f_{s-1}$ belongs to
$\calF_{s-2}$. Grouping the possible prefixes by $(c,z)$
gives exactly the six nonempty rows of Table~\ref{tab: lift table}, so $f\in L(g)$.

Conversely, every facet listed in Table~\ref{tab: lift table} satisfies the conditions above hence is not in the first three blocks.
Different suffixes give different lifted words, and the prefixes within each lift list are distinct.
\end{proof}


The next two lemmas are used in the proof of Lemma~\ref{lem:recursive-tail-shellable}.  In
the statements below, $L(g)$ refers to the notation
of Table \ref{tab: lift table}.

\begin{lemma}\label{lem: B_s3 earlier-suffix}
Put $m=s-2$.
Let $g',g\in\calF_m$ satisfy $g'<_{\calS_m}g$,
and let $f\in L(g)$.
If $p'g'\in\calF_s$, where $p'$ is a two-letter word, then $p'g'<_{\calS_s}f.$
\end{lemma}

\begin{proof}
    If $p'g'$ lies in one of the first three blocks, $B_s^{(0)}$, $B_s^{(1)}$, or $B_s^{(2)}$, then $p'g' <_{\calS_s} f$.
    If $p'g' \in B_s^{(3)}$, then $p'g' \in L(g')$ by Lemma~\ref{lem: B_s0123 partition F_s}.
    Since facets in $L(g')$ are earlier than the facets in $L(g)$ as $g' <_{\calS_m} g$, we get $p'g' <_{\calS_s} f$.
\end{proof}

\begin{lemma}\label{lem: B_s3 endpoints 01 12 when 0 witness coord}
Let $k\ge2$.
Every facet $g \in \calF_k$ with $(g_0,g_{k-1})\in \set{(0,1),(1,2)}$ has an earlier facet $g'<_{\calS_k}g$ that differs from $g$ only at coordinate $0$.
\end{lemma}

\begin{proof}
    For $k = 2$, use $01 \mapsto 31$ and $12 \mapsto 02$.
    For $k \ge 3$, write the endpoints as $(a,a+1)$ with $g_0 = a$.
    If possible, change $g_0$ to a high color avoiding $g_1$ and $a+2 = g_{k-1} + 1$; the result lies in $B_s^{(0)}$.
    Otherwise, $g_1 = 3-a$, and we can change $g_0$ to $1-a$.
    If $g_2 \neq a$, this changes a facet in $V_a$ into a facet in $U_{1-a}$ which is earlier.
    If $g_2 = a$, then the word $f = g_2g_3\cdots g_{k-1}$ has endpoints $(a,a+1)$, and $g_0g_1$ changes from $a(3-a)$ to $(1-a)(3-a)$; then $g \in L(f)$, where $g$ is the third element in the list, and the new word obtained by changing $a$ to $1-a$ at coordinate 0 is second.
    Thus, the replacement is earlier in every case.
\end{proof}

\begin{lemma}\label{lem:recursive-tail-shellable}
Let $s\ge3$, and suppose that $\calS_{s-2}$ is a shelling.  Appending $B_s^{(3)}$ in its prescribed recursive order
to the first three blocks gives a shelling of $\ind(G_s)$.
\end{lemma}

\begin{proof}
    Fix $f \in B_s^{(3)}$ and a facet $u <_{\calS_s} f$.
    We will find $f' <_{\calS_s} f$ differing from $f$ at exactly one coordinate, satisfying Lemma~\ref{lem: ridge criterion}.
    For $s = 3$, we have $B_s^{(3)} = (032, 121)$.
    The earlier ridge witnesses at each coordinate 0,1,2 for $032$ and $121$ are $232, 012, 031$ and $021, 101, 123$, respectively.

    Suppose $s \ge 4$, and put $m = s-2$ and $\ell = s - 1$.
    
    \emph{Lifting a suffix witness.} Since $f \in B_s^{(3)}$, there is some $g \in \calF_m$ and $a,b \in \ZZ_4$ such that $f = abg \in L(g)$ where $abg$ is the concatenation of the two-letter word $ab$ with $g$.
    If $r <_{\calS_m} g$, the inductive shelling hypothesis gives a ridge witness $g' <_{\calS_m} g$ differing from $g$ only at one coordinate $j$ where $r_j \neq g_j$.
    The word $abg'$ is a facet precisely when
    $$
        b \neq g_0',\qquad a \neq g_{m-1}'+1.
    $$
    If $abg'$ is a valid facet, then it is either in the earlier blocks or earlier than $f$ in $B_s^{(3)}$.
    If $0 < j < m-1$, then $abg'$ is always a valid facet in $\calF_s$.
    For $j = 0$, the condition $b = g_{m-1} + 1$ suffices; for $j = m-1$, the condition $a = g_0$ suffices.
    In either case, the required inequality follows from the closing condition of $g'$.
    Note that if $r = u_2 \cdots u_\ell$, then the lifted witness $abg'$ automatically changes a coordinate where $u$ and $f$ differ.

    \emph{Case 1:} $g \not\in H_m$.
    Table~\ref{tab: lift table} gives $g_{m-1} \in \set{1,2}$, so $g_0$ must be high, which gives
    $$
        L(g) = (f),\qquad f = a(3-a)g,\qquad (g_0,g_{m-1}) = (a+2, 2-a),\qquad a \in \set{0,1}.
    $$
    There are earlier ridge witnesses at $0,1,\ell$ given by
    $$
    \begin{tabular}{c|c|c}
       coordinate & new color & location of $f'$ \\
       \hline
       0 & $a+2$ & $B_s^{(0)}$\\
       1 & $1-a$ & $B_s^{(1)}$\\
       $\ell$ & $q \in \set{d_a,a+1} \setminus \set{f_{\ell - 1}}$ & $B_s^{(0)} \cup V_a$ \\
    \end{tabular}
    $$
    If $u$ differs from $f$ at any one of these coordinates, use the witness above.
    Otherwise, we have $(u_0,u_1,u_\ell) = (a,3-a,2-a)$, which excludes the first three blocks.
    Thus $u$ belongs to $B_s^{(3)}$ with $u <_{\calS_s} f$, and hence there is some suffix $r \in \calF_m$ with $r <_{\calS_m} g$.
    Since $r_{m-1} = u_\ell = f_\ell = g_{m-1}$, the induction hypothesis gives the required witness, keeping the last coordinate unchanged.
    Since $b = f_1 = 3-a = (2-a)+1 = g_{m-1} + 1$, any other coordinate where $r$ and $g$ differ gives a ridge witness by the $abg'$ lifting.

    \emph{Case 2:} $g \in H_m$.
    Write $c = g_0, z = g_{m-1}$, $v = z+1$, and $h = 5 - v$; thus $\set{v,h} = \set{2,3}$.
    Table~\ref{tab: lift table} gives:
    $$
    \begin{tabular}{c|c|c c c c}
       $(g_0,g_{m-1})$  & lift & $f_0$ & $f_1$ & $f_2$ & $f_\ell$ \\
       \hline
       & $X$ & $\bar{c}$ & $c+2$ & $c$ & $c+1$\\
       $(c,c+1)$ & $Y$ & $\bar{c}$ & $3-c$ & $c$ & $c+1$\\
        & $Z$ & $c$ & $3-c$ & $c$ & $c+1$\\
        \hline
       $(c,2-c)$ & $W$ & $c$ & $3-c$ & $c$ & $2-c$\\
    \end{tabular}
    $$
    The order on the first lift list when $(g_0,g_{m-1}) = (c,c+1)$ is $X,Y,Z$; $L(g) = (X,Y,Z)$.
    When $(g_0,g_{m-1}) = (c,2-c)$, we have $L(g) = (W)$, hence $f = W$.
    Note that any facet $F \in \calF_s$ whose coordinates $0, 1, 2, \ell$ match one of the four patterns described above must be in $B_s^{(3)}$; hence there is some suffix $G \in \calF_m$ where $F \in L(G)$.
    If the four coordinates of $F$ match one of the patterns in the above table, we will simply say $F$ has an $X$, $Y$, $Z$, $W$-pattern, respectively.

    Table~\ref{tab: witness for liftings} describes the ridge witnesses $f'$ of $f$ at the given coordinates.
    
    \begin{table}[h]
        \centering
    \begin{tabular}{c|c|l|c}
       $f$ & coordinate  & new color, or $f'$ & location of $f'$ \\
       \hline
        $X,W$ & 0 & $f'_0 = h$ & $B_s^{(0)}$\\
        $Z$ & 0 & $f' = Y$ & $L(g)$\\
        $Y$ & 1 & $f' = X$ & $L(g)$\\
        $Z,W$ & 1 & $f_1' = \bar{c}$ & $B_s^{(1)}$\\
        $Y,Z$ & 2 & $f'_2 \in \set{\bar{c},v}\setminus \set{g_1}$ & $U_{\bar{c}} \cup V_c$ \\
        $X,Y$ & $\ell$ & $f'_\ell \in \set{d_{\bar{c}},\bar{c} + 1}\setminus \set{f_{\ell - 1}}$ & $B_s^{(0)} \cup B_s^{(2)}$ \\   
    \end{tabular}
        \caption{Ridge witnesses for each lifting $f$ of $g$}
        \label{tab: witness for liftings}
    \end{table}
    There is also a ridge witness of $f$ at 2 when $f = X$: apply Lemma~\ref{lem: B_s3 endpoints 01 12 when 0 witness coord} to $g$ to get an earlier facet $g' \in \calF_m$ differing at coordinate 0 and lift to $\calF_s$, noting that $f_1 = v = z+1$. 

    If $u$ differs from $f$ at any coordinate for which we have constructed an earlier ridge witness, that witness completes the argument. 
    We may therefore assume that $u$ and $f$ agree at all such coordinates, including coordinate $2$ when $f=X$.
    We consider the remaining possibilities below.

    \emph{Case 2.1:} $f \in \set{X,Y}$.
    If $f = X$, then $(u_0,u_2,u_\ell) = (f_0,f_2,f_\ell) = (\bar{c},c,c+1)$.
    So, $u_1$ is high, thus $u$ either has an $X$-pattern or a $Y$-pattern.
    If $f = Y$, then $(u_1,u_2,u_\ell) = (3-c,c,c+1) = (h,c,z)$.
    Properness and closing condition give $u_0 \not\in \set{h,z+1}$, and so $u$ has a $Y$- or $Z$-pattern.
    In both cases of $f$, $u \in B_s^{(3)}$, and hence there is an $r \in \calF_m$ with $u \in L(r)$.
    Hence $u <_{\calS_s} f$ gives $r <_{\calS_m} g$.
    The endpoints of $r$ and $g$ agree, whence the induction hypothesis supplies a witness $g' <_{\calS_m} g$ differing at a coordinate not at the end points, thus it lifts to a witness of $f$.

    \emph{Case 2.2:} $f = Z$, or $f = W$ with $u_2 = c$. 
    Here, $u_0 = u_2 = c$ and $u_1 = 3-c$.
    The suffix $r = u_2\cdots u_\ell$ is a facet in $\calF_m$: the closing condition follows from $u_2 = u_0 \neq u_\ell + 1$.
    If $r \not\in H_m$, then $r \in B_m^{(0)}$, which precedes $g$.
    If $r \in H_m$, then $u$ has a $Z$- or $W$-pattern.
    Similar to Case 2.1, $r <_{\calS_m} g$.
    Since $r_0 = u_2 = g_0$, the facet $g' \in \calF_m$ obtained by the induction hypothesis has $g'_0 = g_0$.
    In particular, $abg'$ is a valid facet in $\calF_s$ which is a ridge witness of $f$ since $f_0=g_0=c$.

    \emph{Case 2.3:} $f = W$ with $u_2 \neq c = f_2$.
    Here, $u_0 = f_0 = c$ and $u_1 = f_1 = 3-c = v$.
    We have the following four cases to consider.
    \begin{enumerate}
     \item $f_3 = g_1 \neq h$. Replace $f_2$ by $h$ in $f$, giving $f' = cvhg_1\cdots g_{m-1}$, a facet since $h \neq v$ and $h \neq g_1$.
        Its suffix $\tilde{g} = hg_1\cdots g_{m-1}$ lies in $\calF_m$, since $h \neq v = g_{m-1}+1$.
        Since $\tilde{g}$ begins with a high color, $\tilde{g} \notin H_m$, so $\tilde{g} <_{\calS_m} g$.
        Hence $f' <_{\calS_s} f$ by Lemma~\ref{lem: B_s3 earlier-suffix}, and $f'$ changes coordinate $2$, where $u_2 \neq c = f_2$.

        \item $f_3 = g_1 = h$ and $u_3 \neq h$.
        Let $r = htg_2\cdots g_{m-1} \in \calF_m$, where $t \not\in \set{h,g_2}$ when $m \geq 3$ and $t \not\in \set{h,h-1}$ when $m = 2$; i.e., obtain $r$ from $g$ by replacing the first two colors by $h$ and $t$.
        Then, $r \in B_s^{(0)}$, and so $r <_{\calS_m} g$.
        The induction hypothesis gives a facet $g' <_{\calS_m} g$ where $g'$ differs from $g$ at either 0 or 1, but only at one coordinate.
        Hence the lift $f' = cvg'$ differ from $f$ at either 2 or 3.
        Since $u$ and $f$ differ at both coordinates 2 and 3, $f'$ is the required witness of $f$.
        
        \item  $f_3 = g_1 = u_3 = h$ and $u_\ell \neq z$.
        Here, $m \ge 3$ since $m=2$ implies $\ell = 3$, so $u_\ell = u_3 = h = g_1 = z$.
        This time, let $r = vg_1\cdots g_{m-2}q$, where $q \not\in \set{g_{m-2}, z}$; $r$ is a valid facet in $\calF_m$ since $v \neq h = g_1$ and $q \neq z = v - 1$.
        Then $r \in B_m^{(0)}$.
        The inductive hypothesis provides $g' <_{\calS_m} g$ where $g'$ differs from $g$ at either 0 or $m-1$, but at only one coordinate.
        Hence the lift $f' = cvg'$ differs from $f$ at either 2 or $\ell$, where $f$ and $u$ differ at both coordinates.
        
        \item $f_3 = g_1 = u_3 = h$ and $u_\ell = z$.
        Then $\set{u_1,u_3} = \set{v,h} = \set{2,3}$.
        Hence $u_2$ must be low by properness.
        Also, as $u_2 \neq c$, we must have $u_2 = \bar{c}$.
        Thus the suffix of $u$, $r = u_2\cdots u_{\ell}$ has $(u_2,u_{m-1}) = (\bar{c},2-c) = (\bar{c},\bar{c} + 1)$.
         Thus the suffix of $u$, $r = u_2\cdots u_{\ell}$, has $(r_0,r_{m-1}) = (u_2,u_\ell) = (\bar{c},2-c) = (\bar{c},\bar{c} + 1)$.
        Hence, $u = cvr$ has an $X$-pattern (by replacing $c$ with $\bar{c}$ and vice versa in the table).
        Thus, $u \in B_s^{(3)}$, and $u <_{\calS_s} f$ gives $r <_{\calS_m} g$, which provides the required witness of $f$ by induction hypothesis.
    \end{enumerate}
    
    Every earlier $u$ is covered when $f \in B_s^{(3)}$, with Lemma~\ref{lem: B_s012 is shellable} supplying the shelling of the first three blocks.
\end{proof}

\begin{proof}[Proof of Theorem~\ref{thm: Ind(G_s) is shellable}]
The prescribed orders
$$
\calS_1 = (2,3,0,1),\qquad \calS_2=(23,20,30,31,13,01,02,12)
$$
are shellings.

Let $s\ge3$, and assume inductively that
$\calS_{s-2}$ is a shelling of $\ind(G_{s-2})$.
By Lemma~\ref{lem: B_s012 is shellable}, the first
three blocks form a shelling.
By Lemma~\ref{lem:recursive-tail-shellable},
the recursive tail can be appended in its prescribed order.
Finally, Lemma~\ref{lem: B_s0123 partition F_s} shows that
the resulting order contains every facet of $\ind(G_s)$
exactly once.
Therefore $\calS_s$ is a shelling of $\ind(G_s)$.
\end{proof}

\section*{Acknowledgments}
The authors thank Keri Ann Sather-Wagstaff for numerous conversations and advice on the journey to discovering the shelling order on $\ind(G_s)$.  Van Tuyl's research is supported by NSERC Discovery Grant 2024--05299. 

\section*{AI Statement}

The authors used ChatGPT-6 Astra (OpenAI) as an aid in checking computations and finding the shelling order in Theorem~\ref{thm: Ind(G_s) is shellable}; ChatGPT checked many shelling candidates for $s$ values up to $15$ to find patterns in the possible shelling orders based on Conjecture~\ref{Conj: Greedy order is a shelling}.
Both ChatGPT-6 Astra and Claude Opus 5.5 (Anthropic)
were used to review the results of this paper.

\printbibliography

\end{document}